\documentclass[11pt]{article}

\usepackage{xspace,amssymb,amsmath,amscd,amsthm,epsfig,
fullpage,etoolbox,stmaryrd}
\makeatletter
\newfont{\footsc}{cmcsc10 at 8truept}
\newfont{\footbf}{cmbx10 at 8truept}
\newfont{\footrm}{cmr10 at 10truept}
\renewcommand{\ps@plain}{%
\renewcommand{\@oddfoot}{\footsc 
  \hfil\footrm\thepage}}
\makeatother
\let\bbmatrix\bordermatrix
\patchcmd{\bbmatrix}{8.75}{8.75}{}{}
\patchcmd{\bbmatrix}{\left(}{\left[}{}{}
\patchcmd{\bbmatrix}{\right)}{\right]}{}{}

\theoremstyle{plain}
\theoremstyle{definition}
\newtheorem{theorem}{Theorem}
\newtheorem{lemma}[theorem]{Lemma}
\newtheorem{prop}[theorem]{Proposition}

\newtheorem{remark}[theorem]{Remark}
\newtheorem{definition}[theorem]{Definition}
\newtheorem{example}[theorem]{Example}

\newcommand{\trmat}[3]{{}_{#3}[{#1}]_{#2}}
\newcommand{\cmat}[3]{{}_{#3}\llbracket{#1}\rrbracket_{#2}}
\newcommand{\cvec}[2]{\llbracket{#1}\rrbracket_{#2}}
\newcommand{\red}{\longmapsto}
\newcommand{\bij}{\equiv}
\newcommand{\ov}[1]{\overline{#1}}
\newcommand{\F}{\mathbb{F}}

\newcommand{\Q}{\mathbb{Q}}
\newcommand{\Z}{\mathbb{Z}}

\newcommand{\mcA}{\mathcal{A}}
\newcommand{\mcB}{\mathcal{B}}
\newcommand{\mcC}{\mathcal{C}}
\newcommand{\mcF}{\mathcal{F}}

\newcommand{\ee}{\mathbf{e}}
\newcommand{\xx}{\mathbf{x}}
\newcommand{\yy}{\mathbf{y}}

\newcommand{\vv}{\mathbf{v}}
\newcommand{\ww}{\mathbf{w}}
\newcommand{\zv}{\mathbf{0}}
\newcommand{\zz}{\mathbf{z}}
\newcommand{\al}{\alpha}
\newcommand{\be}{\beta}
\newcommand{\ga}{\gamma}
\newcommand{\la}{\lambda}
\DeclareMathOperator{\adj}{adj}
\DeclareMathOperator{\arm}{arm}
\DeclareMathOperator{\comp}{comp}
\DeclareMathOperator{\Comp}{Comp}
\DeclareMathOperator{\Des}{Des}
\DeclareMathOperator{\Fix}{Fix}
\DeclareMathOperator{\FQ}{FQ}
\DeclareMathOperator{\GF}{GF}
\DeclareMathOperator{\HHL}{HHL}
\DeclareMathOperator{\Id}{Id}
\DeclareMathOperator{\id}{id}
\DeclareMathOperator{\IDes}{IDes}
\DeclareMathOperator{\inv}{inv}
\DeclareMathOperator{\leg}{leg}
\DeclareMathOperator{\lex}{lex}
\DeclareMathOperator{\maj}{maj}

\DeclareMathOperator{\num}{num}
\DeclareMathOperator{\Par}{Par}
\DeclareMathOperator{\QSym}{QSym}
\DeclareMathOperator{\rw}{rw}
\DeclareMathOperator{\sgn}{sgn}

\DeclareMathOperator{\sort}{sort}

\DeclareMathOperator{\stdz}{stdz}
\DeclareMathOperator{\sub}{sub}
\DeclareMathOperator{\Sym}{Sym}

\DeclareMathOperator{\dg}{dg}
\DeclareMathOperator{\wt}{wt}

\newlength{\cellsize}
\newcommand\tableau[1]{
\vcenter{
\let\\=\cr
\baselineskip=-16000pt
\lineskiplimit=16000pt
\lineskip=0pt
\halign{&\tableaucell{##}\cr#1\crcr}}}

\newcommand{\tableaucell}[1]{{%
\def \arg{#1}\def \void{}%
\ifx \void \arg
\vbox to \cellsize{\vfil \hrule width \cellsize height 0pt}%
\else
\unitlength=\cellsize
\begin{picture}(1,1)
\put(0,0){\makebox(1,1){$#1$}}
\put(0,0){\line(1,0){1}}
\put(0,1){\line(1,0){1}}
\put(0,0){\line(0,1){1}}
\put(1,0){\line(0,1){1}}
\end{picture}%
\fi}}

\begin{document} 
\title{An \emph{Outrageous} Bijective Proof of the $q,t$-Symmetry
 Property of Macdonald Polynomials}
\author{Nicholas A. Loehr}

\maketitle

\begin{abstract}
The modified Macdonald symmetric polynomials satisfy the symmetry
property $\tilde{H}_{\mu}(\xx;q,t) =\tilde{H}_{\mu'}(\xx;t,q)$.
A long-standing open problem asks for a bijective proof of this
property using Haglund's combinatorial formula for $\tilde{H}_{\mu}$.
Specifically, we seek a content-preserving bijection from fillings
of $\mu$ to fillings of $\mu'$ that sends Haglund's statistics
$(\inv_{\mu},\maj_{\mu})$ on the input filling to
$(\maj_{\mu'},\inv_{\mu'})$ on the output filling.
In August 2026, a version of this problem was posed to OpenAI's
frontier AI model as part of the qtBench suite of test problems.
The AI model returned a 31-page preprint containing a very intricate
proposed solution making repeated (implicit) use of the Garsia--Milne
Involution Principle. A detailed analysis of the AI's work by the present
author revealed that its proof was \emph{incomplete}, because certain key
steps relied on algebraic identities instead of explicitly constructed
bijections. This paper presents a fully bijective solution to the symmetry 
problem that is an improved, simplified, corrected, and completed variation
of the AI's general approach. Two especially interesting new ingredients
suggested by the AI are a bijective proof of symmetry of $\tilde{H}_{\mu}$
in the $\xx$-variables and a powerful general technique for bijective
division by certain $q,t$-polynomials. 
\end{abstract}

\section{Introduction}
\label{sec:intro}

The Macdonald symmetric polynomials~\cite{macpaper,macd}
are symmetric polynomials in the variable set $\xx=\{x_1,x_2,\ldots,x_N\}$
with coefficients in the field $\F=\Q(q,t)$. 
There are several variants of these polynomials, 
most notably the \emph{modified Macdonald polynomials} $\tilde{H}_{\mu}$
indexed by integer partitions $\mu$.
Around 2004, Jim Haglund~\cite{hag-mac-conj} proposed a combinatorial 
formula for modified Macdonald polynomials that was subsequently proved by
Haglund, Haiman, and Loehr~\cite{HHL-mac}. This formula has the form
\begin{equation}\label{eq:HHL1}
 \tilde{H}_{\mu}(\xx;q,t)=\sum_{T:\dg(\mu)\rightarrow [N]}
   q^{\inv_{\mu}(T)}t^{\maj_{\mu}(T)}\xx_T,
\end{equation}
where this notation is defined precisely in Section~\ref{subsec:pos-fillings}.
Informally, $T$ is a filling of the diagram of $\mu$ using integers
between $1$ and $N$, and the power of the variable $x_i$ in $\xx_T$
records how many times $i$ appears in $T$. The exponents $\inv_{\mu}(T)$
and $\maj_{\mu}(T)$ are nonnegative integers computed from $\mu$ and $T$
by explicit combinatorial rules; $\inv_{\mu}$ and $\maj_{\mu}$ generalize
the classical inversion and major index statistics for words.
The authors of~\cite{HHL-mac} proved~\eqref{eq:HHL1} by showing that
the right side is a symmetric polynomial in $x_1,\ldots,x_N$ that
satisfies three axioms characterizing the modified Macdonald polynomials.
We discuss these axioms in more detail in~\S\ref{subsec:axioms-for-Hmu}.

A well-known fact about modified Macdonald polynomials 
is the following \emph{$q,t$-symmetry property}: for all partitions $\mu$,
\begin{equation}\label{eq:mac-qt}
 \tilde{H}_{\mu}(\xx;q,t)=\tilde{H}_{\mu'}(\xx;t,q),
\end{equation}
where $\mu'$ is the conjugate partition of $\mu$.
This formula has a linear-algebraic proof 
(spelled out in~\S\ref{sec:strategy}),
based on the observation that both sides of~\eqref{eq:mac-qt}
satisfy the three axioms uniquely determining modified Macdonald polynomials.
It is natural to ask for a \emph{bijective proof} of~\eqref{eq:mac-qt}
based on the combinatorial formula~\eqref{eq:HHL1}. Such a proof would
construct an explicit bijection mapping each filling $T$ of $\dg(\mu)$ to 
some filling $S$ of $\dg(\mu')$, such that 
\begin{equation}\label{eq:bij-req}
 \inv_{\mu}(T)=\maj_{\mu'}(S),\ \maj_{\mu}(T)=\inv_{\mu'}(S),
  \mbox{ and }\xx_T=\xx_S\ \mbox{ for all fillings $T$ of $\dg(\mu)$}. 
\end{equation}
Since both sides of~\eqref{eq:mac-qt} are known to be symmetric in $\xx$,
it suffices to build the bijection for fillings $T$
of partition content, meaning that the exponent sequence in $\xx_T$
is weakly decreasing. An important special case arises by restricting to
the coefficient of $x_1x_2\cdots x_n$ on each side of~\eqref{eq:mac-qt},
where $n$ is the size of $\mu$.
In this case, we reduce to studying \emph{standard} fillings of the
two diagrams, where the symbols $1,2,\ldots,n$ are used once each.

Despite the brevity of the algebraic proof of~\eqref{eq:mac-qt},
the problem of finding a bijective proof of this $q,t$-symmetry
is very difficult and has remained open for more than 20 years.
Gillespie~\cite{gill-mac} solved particular instances of the problem
for standard fillings, including a full solution when $\mu$ is a hook
shape and an analysis for the $q=0$ slice of the problem.
Gillespie, Kaliszewski, and Morse~\cite{GKM} gave a proof for
standard fillings when $q=1$. But the general case of the problem,
even for standard fillings, remained completely unassailable.

This was the state of affairs until summer~2026, when a most remarkable
development occurred. The authors of~\cite{CLIP-qtBench} were interested
in testing the capabilities of new AI models to solve specific kinds
of problems in algebraic combinatorics, such as constructing bijections
or discovering new combinatorial statistics. They created a suite of
30 benchmark problems, called qtBench, which were submitted to some of
OpenAI's most powerful frontier AI models. Problem~24 on this list
asked for a bijective proof of the Macdonald $q,t$-symmetry 
property~\eqref{eq:mac-qt}, restricted to standard fillings.
The authors (and indeed the whole world) were utterly astonished 
when OpenAI's models generated proposed solutions to this problem,
20 other problems in their benchmark suite, and hundreds of other famous 
open questions across all mathematical disciplines.

Having spent many years seeking a solution to~\eqref{eq:mac-qt} 
and other similar bijection-construction questions, I (Loehr) asked 
permission to review the preprint~\cite{P24} generated by the OpenAI
model to solve the Macdonald $q,t$-symmetry problem. After studying this
paper for several weeks, I  communicated my professional opinion
(similar to a referee report) to the authors of~\cite{CLIP-qtBench}.
Here is the key excerpt from that communication:
\begin{quote}
 The paper~\cite{P24} is very badly written, probably incomprehensible
 to anyone who is not an expert in Macdonald polynomials and bijective proofs.
 But it contains ingenious ideas and approaches to this problem. Many of us
 would regard the AI's approach as unacceptable due to excessive use of the
 Garsia--Milne Involution Principle along with unbelievably complicated
 intermediate sets of signed, weighted objects. I, for one, would not reject
 the solution solely on these grounds.

 Unfortunately, there is an instance of CHEATING buried deep in the
 technical details of the AI proof. I do not think this can be repaired,
 so my judgment is that the AI has not provided a fully bijective solution
 to the goal problem. The cheating occurs in the paragraph below equation (6)
 on page 13...
\end{quote}

Here I must explain what is meant by ``cheating,'' an idea that played
a key role in the initial specification of the qtBench suite of problems.
Since formula~\eqref{eq:mac-qt} is already known to be true by a short
algebraic proof, we know in advance that there must exist bijections
meeting the requirements in~\eqref{eq:bij-req}. With this knowledge in hand,
it is trivial to construct a particular bijection $\mcF$ 
by the following method.
Fix the partition $\mu$ and a monomial $q^it^j\xx^{\al}$.
Enumerate all the fillings $T$ of $\dg(\mu)$ having
$\inv_{\mu}(T)=i$, $\maj_{\mu}(T)=j$, and $\xx_T=\xx^{\al}$,
say by listing such $T$ in lexicographic order by their reading words
(defined in~\S\ref{subsec:pos-fillings}).
Similarly enumerate all the fillings $S$ of $\dg(\mu')$ having
$\maj_{\mu'}(S)=i$, $\inv_{\mu'}(S)=j$, and $\xx_S=\xx^{\al}$
in lexicographic order. For all $k$, let $\mcF$ send the $k$th 
filling in the enumeration for $\mu$ to the $k$th filling
in the enumeration for $\mu'$. Assembling these maps for all
choices of $i,j,\al$ gives the required bijection acting on all
fillings of shape $\mu$.

We regard this construction as \emph{cheating} because in order
to know that $\mcF$ really is a bijection, we must invoke the very
algebraic property that the bijection is supposed to be proving!
In the qtBench testing, AI models were specifically instructed to avoid
solutions that cheat in this way. However, the AI's solution~\cite{P24}
to this problem did in fact utilize a closely related form of cheating.
Speaking very roughly, the AI created a bijective proof of~\eqref{eq:mac-qt}
(for standard fillings) by assembling many smaller bijective ingredients.
In at least one crucial step, one of these auxiliary bijections was
constructed by invoking an algebraic proof of a certain identity and
using the lexicographic ordering idea (cheating!) to build a bijective proof 
of the same identity. Here is the key passage on page~13 of~\cite{P24}:
\begin{quote}
For the monomial symmetric function \verb|m_lambda|, \verb|b_E| is one 
if \verb|sort(alpha(E))=lambda| and zero otherwise. Therefore the universal 
identity of section 2 gives, as an identity of auxiliary Laurent polynomials,
\[ \verb|sum_(E:sort(alpha(E))=lambda) weight(W_E)=0. (6)| \]
Fix a total order on all complete auxiliary tokens. 
At each lambda and auxiliary bidegree, pair the
ith positive and ith negative \verb|W_lambda| token. 
Equation (6) proves that none is left over. Keep the
native \verb|R_lambda| filling unchanged in this pairing. All equality 
decisions and counts here concern the finite, explicitly given operator marks, 
not native fillings, their grades, or the desired conjugate-shape counts.
\end{quote}
We do not include more technical details here, except to say that 
the AI's equation (6) is a very intricate algebraic identity
of similar complexity to the main result being proved. The last quoted
sentence can be roughly translated as: ``I did not cheat because I did not
use the final result~\eqref{eq:mac-qt} to build this bijection.'' 
However, this passage is another instance of the general concept of cheating,
in which a function is only known to be a bijection by invoking the algebraic
property that bijection is being used to prove. Another instance of
cheating occurs later in the AI's analysis of a certain determinant;
see~\S\ref{sec:compare-AI} for details.

Although we judge~\cite{P24} to have gaps in its bijective reasoning,
the AI's general approach to this problem is very compelling. 
The goal of the current paper is to present an explicit bijective proof
of the full result~\eqref{eq:mac-qt} that I developed following my
careful study of the AI's paper. Certain aspects of the solution here mimic
what the AI did, but there are also many new ingredients. The overall
proof strategy simplifies the AI's method, fills in omitted details,
and offers improved exposition compared to the AI. Most critically,
we supply several critical bijections (missing from the AI's presentation)
that patch all the gaps due to cheating in the AI's solution.

As already remarked, the AI makes repeated and relentless use 
of the Garsia--Milne Involution Principle~\cite{GM-invo}
and related general techniques for constructing bijections
in settings involving formal power series~\cite{joichi-stanton}
and matrix algebra~\cite{LM-bij}. The AI does not cite any of this literature.
Roughly speaking, the AI starts with the linear-algebraic proof 
of~\eqref{eq:mac-qt} (based on the axioms characterizing $\tilde{H}_{\mu}$)
and tries to translate every step into an explicit bijection.
Some of these steps --- such as plethystic substitutions, matrix inversions,
and divisions by huge polynomials in $q$ and $t$ --- do not seem amenable
to bijective proofs at all, yet the AI mostly succeeds in executing 
its agenda. 

The ultimate product (even after simplifications and
gap-patching) is an enormously complicated bijection that can 
only be described as outrageous.  This bijection is surely
useless from the viewpoint of computational efficiency and does not
even reveal new properties of Macdonald polynomials, since every step
is a bijective version of a previously known algebraic fact.
Moreover, on the very day this preprint first appeared, Graham Hawkes
announced his own independent bijective solution~\cite{hawkes} 
to the Macdonald $q,t$-symmetry problem that was found without any
study of the AI's work~\cite{P24}, though it also relies on the
Garsia--Milne Involution Principle.
The real value of the current work is how it showcases
the far-reaching power of general bijection-construction tools
to mimic abstract algebraic arguments. Despite their unexpected versatility,
these tools are sufficiently delicate that substantial skill 
and creativity are still needed to apply them successfully to a problem 
of this caliber.

The rest of this paper is organized as follows. 
Section~\ref{sec:background} recalls some needed background and definitions
concerning combinatorial objects, symmetric and quasisymmetric polynomials,
and linear algebra.
Section~\ref{sec:comb-mac} presents the various combinatorial 
formulas from~\cite{HHL-mac} for Macdonald polynomials and their
plethystic transforms.
Section~\ref{sec:strategy} prepares the way for the bijective proof
by describing the normalization and triangularity axioms for $\tilde{H}_{\mu}$
and presenting a linear-algebraic proof of~\eqref{eq:mac-qt} based
on these axioms.
Section~\ref{sec:bij-infra} develops some general bijective infrastructure
needed to execute the proof. The first three subsections review material
on bijective matrix algebra from~\cite{LM-bij}. The next two subsections
discuss bijective division via geometric series and the AI's 
Exposed Unit Theorem. The section concludes with a high-level outline
of the bijective proof of~\eqref{eq:mac-qt}.
Section~\ref{sec:bij-symm-Xvars} proves the AI's significant auxiliary result,
namely a bijective proof that $C_{\mu}(\xx;q,t)$ really is a symmetric
polynomial in $x_1,x_2,\ldots,x_N$.
Section~\ref{sec:invo-HHL} looks more closely at two involutions
from~\cite{HHL-mac} that play a crucial role in the current proof.
Section~\ref{sec:main-bij} presents the remaining details of the proof 
by assembling matrix bijections and involutions that are absent from
the AI's description due to its cheating.
Finally, Section~\ref{sec:compare-AI} gives a more detailed technical
discussion of the contents of the AI preprint~\cite{P24} with a 
comparison to the approach in the current paper.

\section{Notation and Background}
\label{sec:background}

In principle, the bijective proof given below might have been
described without invoking any specific technical knowledge of symmetric
functions, quasisymmetric functions, plethystic calculus, etc.
In practice, many steps in the construction would seem completely
mysterious and unmotivated to a reader unfamiliar with this theory.
Thus we include the relevant background information on these topics.
The reader may consult references such as~\cite{loehr-comb,macd,sagan,stanvol2}
for more details.

\subsection{Compositions and Partitions}
\label{subsec:comp-par}

Throughout the discussion, we fix a positive integer $n$ 
and a set of $N$ formal variables $\xx=\{x_1,x_2,\ldots,x_N\}$
where $N\geq n$. For our purposes, it suffices to take $N=n$.
A \emph{composition of $n$} is a sequence of positive integers 
$\al=(\al_1,\al_2,\ldots,\al_s)$ where $\al_1+\al_2+\cdots+\al_s=n$.
A \emph{partition of $n$} is a composition of $n$ where the parts
are weakly decreasing. By appending some zero parts, we may view 
compositions of $n$ and partitions of $n$ as sequences with $N$ entries.
Write $\Comp(n)$ for the set of compositions of $n$.
Write $\Par(n)$ for the set of partitions of $n$.
For any composition $\al$, let $\sort(\al)$ be the partition
obtained by rearranging the parts of $\al$ into weakly decreasing order.

The \emph{diagram} of a partition $\mu=(\mu_1,\ldots,\mu_N)\in\Par(n)$ 
is the set
\[ \dg(\mu)=\{(i,j)\in\Z^2:1\leq i\leq N,1\leq j\leq \mu_i\}. \]
We draw this diagram as an array of unit boxes following the French notation,
where $(i,j)$ refers to the box in the $i$th row from the bottom
and the $j$th column from the left. The \emph{conjugate partition} $\mu'$ 
has parts $(\mu'_1,\ldots,\mu'_N)$ where $\mu'_j$ is the number of
boxes in the $j$th column of $\dg(\mu)$. For example, $\mu=(4,3,2)\in\Par(9)$ 
has conjugate $\mu'=(3,3,2,1)$, with associated diagrams:
\[ \dg(\mu)=\tableau{{}&{}\\{}&{}&{}\\{}&{}&{}&{}}\qquad
   \dg(\mu')=\tableau{{}\\{}&{}\\{}&{}&{}\\{}&{}&{}} \]
Given a cell $c\in\dg(\mu)$, let $\arm(c)$ be the number of cells
of $\dg(\mu)$ to the right of $c$ in the same row, and let 
$\leg(c)$ be the number of cells of $\dg(\mu)$ above $c$ in the same
column. For example, the cell $c$ in the lower-left corner of $\dg(4,3,2)$
has $\arm(c)=3$ and $\leg(c)=2$.

The set of integer sequences of length $N$ is totally ordered by the 
lexicographic order. Given $a=(a_1,\ldots,a_N)$ and $b=(b_1,\ldots,b_N)$, 
$a\geq_{\lex} b$ means $a=b$ or else $a_i>b_i$ for the least $i$ where
$a_i\neq b_i$. The lex order relation restricts to a total ordering
on the sets $\Comp(n)$ and $\Par(n)$. We also need the dominance partial
ordering on the set $\Par(n)$. For partitions $\la,\mu$ of $n$, 
we say $\la$ \emph{dominates} $\mu$ and write $\la\unrhd\mu$ to mean 
$\la_1+\cdots+\la_i\geq \mu_1+\cdots+\mu_i$ for all $i\in [N]$. 
If $\la\unrhd\mu$, then $\la\geq_{\lex}\mu$, but
the converse does not always hold. On the other hand,
$\la\unrhd\mu$ if and only if $\mu'\unrhd\la'$.

\subsection{Permutation Statistics}
\label{subsec:perm-stats}

For any integer $m\geq 0$, let $[m]$ be the set $\{1,2,\ldots,m\}$.
Given any word $w=w_1w_2\cdots w_k$ with each $w_i\in [N]$,
the \emph{inversion count} $\inv(w)$ is the number of pairs $(i,j)$
with $1\leq i<j\leq k$ and $w_i>w_j$. The \emph{descent set} of $w$
is $\Des(w)=\{i\in [k-1]: w_i>w_{i+1}\}$, which is a subset of $[k-1]$.
The \emph{major index} of $w$ is $\maj(w)=\sum_{i\in\Des(w)} i$.
The \emph{symmetric group $S_n$} is the set of all bijections
$w:[n]\rightarrow [n]$. Each $w\in S_n$ can be identified with
the word $w(1)w(2)\cdots w(n)$ that is a rearrangement (permutation) 
of the word $12\cdots n$. The \emph{inverse descent set} of $w\in S_n$
is $\IDes(w)=\Des(w^{-1})$, where $w^{-1}$ is the inverse function
of the bijection $w$. We can compute $\IDes(w)$ directly from the
permutation $w$ by noting that $\IDes(w)$ is the set of $i\in [n-1]$
such that $i+1$ appears to the left of $i$ in $w$.
For example, $w=5361724\in S_7$ has $\inv(w)=11$,
$\Des(w)=\{1,3,5\}$, $\maj(w)=9$, and $\IDes(w)=\{2,4\}$.

\subsection{Symmetric Polynomials}
\label{subsec:Sym}

A polynomial $f(\xx)$ is \emph{symmetric} if $f$ is unchanged
under any permutation of the variables $\{x_1,x_2,\ldots,x_N\}$.
To check that $f$ is symmetric, we need only show that
\[ f(x_1,\ldots,x_i,x_{i+1},\ldots,x_N)
  =f(x_1,\ldots,x_{i+1},x_i,\ldots,x_N)\quad\mbox{ for $i=1,2,\ldots,N-1$.} \]
Let $\Sym^n$ be the vector space of symmetric polynomials in $\xx$
that are homogeneous of degree $n$ and have coefficients in the field
$\F=\Q(q,t)$. 

For $\la\in\Par(n)$, the \emph{monomial symmetric polynomial $m_{\la}$}
is the sum of all distinct monomials obtained from 
$\xx^{\la}=x_1^{\la_1}\cdots x_N^{\la_N}$ by permuting the variables.
For $N\geq n$, the indexed set $\{m_{\la}:\la\in\Par(n)\}$ is a basis for 
$\Sym^n$ called the \emph{monomial basis}. 

For a positive integer $k$, the \emph{power-sum symmetric polynomial $p_k$}
is $p_k=x_1^k+x_2^k+\cdots+x_N^k$. For $\la\in\Par(n)$ with $\ell$
positive parts, define $p_{\la}=\prod_{i=1}^{\ell} p_{\la_i}$. For $N\geq n$,
the indexed set $\{p_{\la}:\la\in\Par(n)\}$ is a basis for $\Sym^n$
called the \emph{power-sum basis}.

\emph{Plethysm} is an operation on symmetric functions
that appears in the axioms characterizing Macdonald polynomials.
We need only one special case of the general definition here;
see~\cite{expose} for a detailed exposition of this topic.
Given $f\in\Sym^n$ and a formal variable $z$, the \emph{plethystic
substitution} $f[\xx(z-1)]$ is defined as follows. Write
$f=\sum_{\nu\in\Par(n)} c_{\nu}p_{\nu}$ for uniquely determined
scalars $c_{\nu}\in\F$. Obtain $f[\xx(z-1)]$ by replacing
each occurrence of $p_k$ in the expression for $f$
by $p_k(z^k-1)$. In our applications, we take $z$ to be either $q$ or $t$
(which are scalars in $\F$).

\begin{example}
One readily checks that $m_{(11)}=(p_{(11)}-p_{(2)})/2$. Therefore,
\begin{align*}
 m_{(11)}[\xx(t-1)]&=\frac{(t-1)^2p_{(11)}-(t^2-1)p_{(2)}}{2}
    \\ &=(t^2-2t+1)\frac{p_{(11)}-p_{(2)}}{2}+(1-t)p_{(2)}
    \\ &= (t-1)^2m_{(11)}+(1-t)m_{(2)}.
\end{align*}
\end{example}

\subsection{Quasisymmetric Polynomials}
\label{subsec:QSym}

A polynomial $f(\xx)$ is \emph{quasisymmetric} if for each composition
$\al=(\al_1,\ldots,\al_s)$ and each increasing sequence $i_1<i_2<\cdots<i_s$
of subscripts in $[N]$, the coefficient of $\xx^{\al}$ in $f$ equals
the coefficient of $x_{i_1}^{\al_1}\cdots x_{i_s}^{\al_s}$ in $f$.
Let $\QSym^n$ be the vector space of quasisymmetric polynomials in $\xx$
that are homogeneous of degree $n$ and have coefficients in the field
$\F=\Q(q,t)$. 

For $\al\in\Comp(n)$, the \emph{monomial quasisymmetric polynomial 
$M_{\al}(\xx)$}
is the sum of all monomials $x_{i_1}^{\al_1}\cdots x_{i_s}^{\al_s}$ 
for every choice of increasing subscripts $1\leq i_1<i_2<\cdots<i_s\leq N$.
For $N\geq n$, the indexed set $\{M_{\al}:\al\in\Comp(n)\}$ is a basis 
for $\QSym^n$ called the \emph{monomial basis}. 

For each subset $D$ of $[n-1]$, 
Gessel's \emph{fundamental quasisymmetric polynomial} is
\[ \FQ_{n,D}(\xx)= \sum_{\substack{1\leq w_1\leq w_2\leq\cdots\leq w_n\leq N:
    \\ k\in D\Rightarrow w_k<w_{k+1}}} x_{w_1}x_{w_2}\cdots x_{w_n}. \]
For $N\geq n$, the indexed set $\{ \FQ_{n,D}: D\subseteq [n-1]\}$ is a basis 
for $\QSym^n$ called the \emph{fundamental basis}.

Bases of $\QSym^n$ can be indexed by either compositions of $n$
or subsets of $[n-1]$. Given $n$, there is a natural bijection between these two
indexing sets. A composition $\al=(\al_1,\ldots,\al_s)\in\Comp(n)$ 
is mapped to the subset 
$\sub(\al)=\{\al_1,\al_1+\al_2,\ldots,\al_1+\al_2+\cdots+\al_{s-1}\}$.
A subset $D=\{i_1<i_2<\cdots<i_s\}$ of $[n-1]$ is mapped to the composition
$\comp(n,D)=\{i_1,i_2-i_1,\ldots,i_s-i_{s-1},n-i_s\}$. It is sometimes
convenient to write $M_{n,D}=M_{\comp(n,D)}$ and $\FQ_{\al}=\FQ_{n,\sub(\al)}$.

\subsection{Coordinate Vectors and Matrices of Linear Maps}
\label{subsec:coord-matmap}

Let $V$ be a finite-dimensional vector space over a field $\F$
with a basis $\mcB=(\vv_i:i\in I)$ indexed by a set $I$.
Given $\vv\in V$, there are unique scalars $c_i\in\F$ such that
$\vv=\sum_{i\in I} c_i\vv_i$. We call $c_i$ \emph{the coefficient
of $\vv_i$ in $\vv$} and write $c_i=\vv|_{\vv_i}$. 
The \emph{coordinate vector of $\vv$ relative to $\mcB$} 
is the column vector $[\vv]_\mcB=[c_i:i\in I]$ with rows
indexed by objects in $I$. 

Suppose $W$ is also a vector space over $\F$ with
a finite basis $\mcC=(\ww_j:j\in J)$,
and $T:W\rightarrow V$ is an $\F$-linear map.
The \emph{matrix of $T$ relative to input basis $\mcC$ and output
basis $\mcB$}, written $\trmat{T}{\mcC}{\mcB}$, is the matrix
with rows indexed by $I$ and columns indexed by $J$, where
the entry in row $i$ and column $j$ is $T(\ww_j)|_{\vv_i}$.
Equivalently, for all $j\in J$, column $j$ of $\trmat{T}{\mcC}{\mcB}$
is the coordinate vector $[T(\ww_j)]_{\mcB}$. For any $\ww\in W$,
$[T(\ww)]_{\mcB}=\trmat{T}{\mcC}{\mcB}\cdot [\ww]_{\mcC}$.
We often take $T$ to be the identity map $\id_V:V\rightarrow V$.
Here $\trmat{\id}{\mcC}{\mcB}$ is called the \emph{transition matrix
with input basis $\mcC$ and output basis $\mcB$}. Left-multiplication
by this matrix converts $\mcC$-coordinates to $\mcB$-coordinates.
Similarly, matrix multiplication corresponds to composition of linear maps:
given linear $T:W\rightarrow V$ and $U:V\rightarrow Z$ where
$Z$ has finite basis $\mcA=(\zz_k:k\in K)$,
\[ \trmat{U\circ T}{\mcC}{\mcA}
   =\trmat{U}{\mcB}{\mcA}\cdot\trmat{T}{\mcC}{\mcB}.\]

In this paper, we apply these concepts to the vector spaces $\Sym^n$ and
$\QSym^n$, whose bases are naturally indexed by $\Par(n)$ and $\Comp(n)$,
respectively. The field is always $\F=\Q(q,t)$.  When writing vectors and 
matrices, these index sets are always ordered lexicographically
from the greatest object $(n)$ to the least object $(1,1,\ldots,1)$.
In $\Sym^n$, we use the monomial $m$-basis, the power-sum $p$-basis,
and the modified Macdonald basis. In $\QSym^n$, we use the 
monomial $M$-basis and the fundamental $\FQ$-basis. In addition to
many transition matrices, we need the matrices of various linear maps
on $\Sym^n$ and $\QSym^n$ derived from the plethysm $f\mapsto f[\xx(z-1)]$.

\section{Combinatorial Formulas for $\tilde{H}_{\mu}$ and its Transforms}
\label{sec:comb-mac}

This section defines the elements appearing in the HHL 
formula~\eqref{eq:HHL1} and reviews some related formulas
for $\tilde{H}_{\mu}$ and its plethystic transforms.

\subsection{Standard Fillings}
\label{subsec:std-fillings}

Given a partition $\mu$ of $n$, a \emph{filling of shape $\mu$}
is any function $T:\dg(\mu)\rightarrow [N]$. We visualize such a filling
by placing the number $T(c)$ in cell $c$ for each $c$ in the diagram
of $\mu$.  The \emph{reading word} of $T$, written $\rw(T)$, is found
by scanning the cells of $\dg(\mu)$ from the top row to the bottom row,
reading each row from left to right, and listing the values $T(c)$ 
encountered in this scan. We sometimes identify the filling $T$ with
its reading word $\rw(T)$. A \emph{standard} filling of shape $\mu$
is a bijection $T:\dg(\mu)\rightarrow [n]$. By passing to the reading
word, we can identify the set of standard fillings of a given $\mu$
with the set of permutations $S_n$.

Let $T$ be a standard filling of shape $\mu$.
The \emph{$\mu$-descent set of $T$}, written $\Des_{\mu}(T)$,
is the set of cells $(i,j)$ in the diagram of $\mu$
such that $i>1$ and $T(i,j)>T(i-1,j)$.
The \emph{$\mu$-major index of $T$}, written $\maj_{\mu}(T)$,
is $\sum_{c\in\Des_{\mu}(T)} (1+\leg(c))$.
This definition can be rephrased as follows.
Make a list of \emph{column words of $T$} by reading the values
in each column of $T$ from top to bottom.
Then $\maj_{\mu}(T)$ is the sum of the major indices of 
these column words.

The \emph{$\mu$-inversion statistic for $T$}, written $\inv_{\mu}(T)$,
may also be defined in two equivalent ways. On one hand, given
cells $u,v\in\dg(\mu)$, say that $u$ \emph{attacks} $v$ if and only
if $u$ and $v$ are in the same row with $u$ strictly to the left of $v$,
or $v$ is one row below $u$ and $v$ is strictly to the left of $u$.
An \emph{attack inversion} of $T$ is an ordered pair $(u,v)$ of
cells in $\dg(\mu)$ where $u$ attacks $v$ and $T(u)>T(v)$.
Define $\inv_{\mu}(T)$ to be the total number of attack inversions
minus the quantity $\sum_{c\in\Des_{\mu}(T)} \arm(c)$.

On the other hand, define an \emph{inversion triple} of $T$
to be an ordered triple $(u,v,z)$ of cells in $\dg(\mu)$ 
where $v$ is the cell immediately below $u$, $z$ is strictly 
right of $u$ in the same row as $u$, and
\[ T(u)<T(v)<T(z)\mbox{ or }T(v)<T(z)<T(u)\mbox{ or }T(z)<T(u)<T(v). \]
An \emph{inversion pair} of $T$ is an ordered pair $(u,z)$ of
cells in $\dg(\mu)$ where $u$ and $z$ are in the lowest row of $\dg(\mu)$,
$z$ is strictly right of $u$, and $T(u)>T(z)$. One may check 
(cf.~\cite{HHL-mac}) that $\inv_{\mu}(T)$ is the total number of 
inversion triples and inversion pairs in $T$.  

The \emph{inverse descent set} of a standard filling $T$
is $\IDes(T)=\IDes(\rw(T))$. This may be computed from the diagram
as the set of $i\in [n-1]$ such that $i+1$ appears in $T$ in a higher row
than $i$, or $i+1$ is in the same row as $i$ and to the left of $i$
in that row. We may view $\inv_{\mu}$ and $\maj_{\mu}$ as permutation
statistics on $S_n$ by defining $\inv_{\mu}(\rw(T))=\inv_{\mu}(T)$
and $\maj_{\mu}(\rw(T))=\maj_{\mu}(T)$.

\begin{example}
Consider this standard filling of shape $\mu=(3,3,2,1)$:
\[ T=\tableau{ {7} \\ 
               {6}&{9}\\
               {8}&{3}&{2}\\
               {5}&{4}&{1} } \]
Write $c_i$ for the cell containing $i$ in $T$.
We find $\rw(T)=769832541\in S_9$, $\IDes(T)=\{1,2,4,5,6,8\}$,
$\Des_{\mu}(T)=\{(4,1),(2,1),(3,2),(2,3)\}=\{c_7,c_8,c_9,c_2\}$, and
$\maj_{\mu}(T)=1+3+1+1=6=\maj(7685)+\maj(934)+\maj(21)$.
We count inversion pairs of $T$ by looking for ordinary inversions
in the lowest row of $T$. There are 3 of these: 5 before 4, 5 before 1,
and 4 before 1. 
Then the inversion triples of $T$ are $(c_3,c_4,c_2)$ and $(c_6,c_8,c_9)$,
so $\inv_{\mu}(T)=3+2=5$.  Computing $\inv_{\mu}(T)$ via the other method,
we find these seven attack inversions:
\[ (c_9,c_8),\ (c_8,c_3),\ (c_8,c_2),\ (c_3,c_2),\ 
   (c_5,c_4),\ (c_5,c_1),\ (c_4,c_1). \]
We subtract $\arm(c_7)+\arm(c_8)+\arm(c_9)+\arm(c_2)=0+2+0+0$
to obtain $\inv_{\mu}(T)=7-2=5$, as before.
\end{example}

Define \emph{Haglund's combinatorial Macdonald polynomials} by the formula
\begin{equation}\label{eq:HHL-FQ}
 C_{\mu}(\xx;q,t)=\sum_{w\in S_n} q^{\inv_{\mu}(w)}t^{\maj_{\mu}(w)}
    \FQ_{n,\IDes(w)}(\xx)\qquad\mbox{ for $\mu\in\Par(n)$}. 
\end{equation}

\begin{example}
Take $\mu=(2,1)$. The six standard fillings of this shape are shown here:
\[ \tableau{{1}\\{2}&{3}}\quad
   \tableau{{1}\\{3}&{2}}\quad
   \tableau{{2}\\{1}&{3}}\quad
   \tableau{{2}\\{3}&{1}}\quad
   \tableau{{3}\\{1}&{2}}\quad
   \tableau{{3}\\{2}&{1}} \]
For a filling $T$ with reading word $w_1w_2w_3$, note that
$\inv_{\mu}(T)=\inv(w_2w_3)$ and $\maj_{\mu}(T)=\maj(w_1w_2)$. 
Thus, $C_{(2,1)}(\xx;q,t)$ is
\begin{multline*}
  q^0t^0\FQ_{3,\emptyset} +q^1t^0\FQ_{3,\{2\}} +q^0t^1\FQ_{3,\{1\}}
 +q^1t^0\FQ_{3,\{1\}} +q^0t^1\FQ_{3,\{2\}} +q^1t^1\FQ_{3,\{1,2\}}
\\ = 1\FQ_{3,\emptyset}+(q+t)\FQ_{3,\{1\}}+(q+t)\FQ_{3,\{2\}}
   +qt\FQ_{3,\{1,2\}}.
\end{multline*}
\end{example}

Problem~24 in qtBench~\cite{CLIP-qtBench} requests an explicit
bijection $\mcF$ on $S_n$ that sends the statistic pair
$(\inv_{\mu},\maj_{\mu})$ to $(\maj_{\mu'},\inv_{\mu'})$.
If such $\mcF$ has the additional property of preserving $\IDes$,
then the full $q,t$-symmetry result~\eqref{eq:mac-qt} would follow at once.
In an obscure passage of~\cite{P24}, the AI seems to suggest there is 
some combinatorial barrier to producing $\mcF$ having this
additional property. Our approach does not build such an $\mcF$ directly,
but instead builds bijections on fillings of partition content,
described next.

\subsection{Positive Fillings}
\label{subsec:pos-fillings}

A \emph{positive filling} of $\dg(\mu)$ is any function
$T:\dg(\mu)\rightarrow [N]$. The reading word $\rw(T)=w_1w_2\cdots w_n$
of a positive filling is defined in the same way as before.
We can define $\Des_{\mu}(T)$, $\maj_{\mu}(T)$, and $\inv_{\mu}(T)$
by the same formulas used earlier, once we specify how to break ties
when two equal symbols are compared. The rule is that earlier occurrences
of a value $v$ in the reading word are considered less than later
occurrences of the same value $v$.

Another way to phrase this rule is via the \emph{standardization operation}
on positive fillings. Starting with such a filling $T$ and its reading
word $w$, we renumber the symbols in $w_1w_2\cdots w_n$ as $1,2,\ldots,n$
by the following algorithm. Smaller symbols in the reading word get
relabeled before larger symbols. Equal occurrences of the same symbol
in the reading word get relabeled from left to right. The relabeled 
word is a permutation in $S_n$ that is the reading word of a unique
standard filling $S=\stdz(T)$ called the \emph{standardization of $T$}.
We may define $\Des_{\mu}(T)=\Des_{\mu}(S)$, $\maj_{\mu}(T)=\maj_{\mu}(S)$,
and $\inv_{\mu}(T)=\inv_{\mu}(S)$. Define the \emph{content monomial}
$\xx_T$ by letting the power of $x_i$ in $\xx_T$ be the number
of $i$s in $\rw(T)$, for $i=1,2,\ldots,N$. The \emph{content of $T$},
written $c(T)$, is the list of exponents in $\xx_T$ 
(where we may omit trailing zeroes). Let $\mcF(\mu,\ga)$ be the
set of all positive fillings of shape $\mu$ and content 
$\ga=(\ga_1,\ldots,\ga_N)$.

\begin{example}
A filling $T$ of shape $\mu=(4,3)$ and its standardization $S$ are shown here:
\[ T=\tableau{ {2}&{3}&{2}\\ 
               {1}&{3}&{2}&{1} } \qquad
   S=\tableau{ {3}&{6}&{4}\\ 
               {1}&{7}&{5}&{2} } \]
The array $\left[\begin{array}{c} 2321321 \\ 3641752 \end{array}\right]$
shows how $\rw(T)$ is relabeled to become $\rw(S)$. First we relabel the
two $1$s (from left to right) as $1$ and $2$. Next we relabel the three
$2$s (from left to right) by $3,4,5$. Then we relabel the two $3$s
by $6,7$. Both $T$ and $S$ have $\maj_{\mu}=1$ and $\inv_{\mu}=4$.
$T$ has content $(2,3,2)$, and $\xx_T=x_1^2x_2^3x_3^2$.
\end{example}

By combining the standardization algorithm with the definition of
$\FQ_{n,D}$ (see~\S\ref{subsec:stdz-bij-mat} for details), 
formula~\eqref{eq:HHL-FQ} can be rewritten to give
the following expansion of $C_{\mu}$ into individual monomial terms.
\begin{equation}\label{eq:HHL-indiv-mon}
 C_{\mu}(\xx;q,t)=\sum_{T:\dg(\mu)\rightarrow [N]} 
    q^{\inv_{\mu}(T)}t^{\maj_{\mu}(T)}\xx_T \qquad\mbox{ for $\mu\in\Par(n)$}. 
\end{equation}

The following short argument shows that $C_{\mu}$ is a 
\emph{quasisymmetric} polynomial.
A positive filling $T$ is \emph{compressed} if the content of $T$
is a composition, meaning all zero parts in $c(T)$ (if any) occur at the end.
Any filling $T$ has an associated compressed filling obtained as follows.
Say symbols $i_1<i_2<\cdots<i_k$ actually occur in $T$. Relabel each
occurrence of $i_j$ by $j$, for $j=1,2,\ldots,k$. It is immediate that
$T$ and its compression have the same statistics. Comparing the compression
process to the definition of $M_{\al}$, we easily deduce the following
from~\eqref{eq:HHL-indiv-mon}.

\begin{prop}\label{prop:HHL-M}[$M_{\al}$-expansion of $C_{\mu}$]
For every partition $\mu$ of $n$,
\begin{equation}\label{eq:HHL-M}
 C_{\mu}(\xx;q,t)=\sum_{\al\in\Comp(n)} M_{\al}(\xx)
  \sum_{\substack{T:\dg(\mu)\rightarrow [N]\\ c(T)=\al}}
    q^{\inv_{\mu}(T)}t^{\maj_{\mu}(T)}.
\end{equation}
\end{prop}

In fact, $C_{\mu}$ is always a \emph{symmetric} polynomial in the 
$x$-variables, but this is hard to prove. Section~10 of~\cite{HHL-mac} gives a 
combinatorial proof based on iterated inclusion-exclusion arguments.
A major new contribution of the AI's paper~\cite{P24} is a translation
of these arguments into a bijective proof of the symmetry of $C_{\mu}$
(see~\S\ref{sec:bij-symm-Xvars}). These bijections are needed as an ingredient
in the proof of the $q,t$-symmetry property. Once symmetry in $\xx$ is
known by whatever means, we can rewrite~\eqref{eq:HHL-indiv-mon} as follows.

\begin{prop}\label{prop:HHL-m}[$m_{\la}$-expansion of $C_{\mu}$]
For every partition $\mu$ of $n$,
\begin{equation}\label{eq:HHL-m}
 C_{\mu}(\xx;q,t)=\sum_{\la\in\Par(n)} m_{\la}(\xx)
  \sum_{\substack{T:\dg(\mu)\rightarrow [N]\\ c(T)=\la}}
    q^{\inv_{\mu}(T)}t^{\maj_{\mu}(T)}.
\end{equation}
\end{prop}

Our bijective proof of~\eqref{eq:mac-qt} uses this formula as its starting
point. For each $\mu,\la\in\Par(n)$, we will construct a bijection from
$\mcF(\mu,\la)$ onto $\mcF(\mu',\la)$ such that
the statistics $(\inv_{\mu},\maj_{\mu})$ on the input filling become
the statistics $(\maj_{\mu'},\inv_{\mu'})$ on the output filling.

\subsection{Signed Fillings}
\label{subsec:signed-fillings}

In~\cite{HHL-mac}, the authors provide combinatorial interpretations
for the plethystic transforms $C_{\mu}[\xx(q-1)]$ and $C_{\mu}[\xx(t-1)]$
based on signed fillings of $\dg(\mu)$. 

For the transform involving $q$,
fillings use the following totally ordered alphabet, 
where $\ov{i}$ always stands for $-i$:
\[ \mcA_1=\{1 <_1 \ov{1} <_1 2 <_1 \ov{2} <_1 \cdots <_1 N <_1 \ov{N} \}. \]
A \emph{type 1 signed filling of shape $\mu$} is any function
$T:\dg(\mu)\rightarrow\mcA_1$. The reading word $\rw(T)=w_1w_2\cdots w_n$
is defined as before. We standardize $T$ by relabeling the symbols
in $\rw(T)$ to be $1,2,\ldots,n$ as follows. Smaller symbols
(relative to $<_1$) get relabeled prior to larger symbols.
Equal occurrences of the same positive symbol
in the reading word get relabeled from left to right. 
Equal occurrences of the same negative symbol
in the reading word get relabeled from right to left.
The relabeled word is a permutation in $S_n$ that is the reading word 
of a unique standard filling $S=\stdz(T)$ called the 
\emph{standardization of $T$}. Define $\Des_{\mu}(T)=\Des_{\mu}(S)$, 
$\maj_{\mu}(T)=\maj_{\mu}(S)$, and $\inv_{\mu}(T)=\inv_{\mu}(S)$. 
The \emph{(absolute) content of $T$} is the sequence $c(T)=(c_1,c_2,\ldots,c_N)$
where $c_k$ is the total number of $k$s and $\ov{k}$s in $\rw(T)$.
The \emph{content monomial} of $T$ is $\xx_{|T|}=\prod_{k=1}^N x_k^{c_k}$.
Let $\num^+(T)$ and $\num^-(T)$ be the number of positive and negative
letters in $\rw(T)$, respectively.

\begin{prop}[Equation~(40) in~\cite{HHL-mac}]\label{prop:HHL-sign1}
For all $\mu\in\Par(n)$,
\begin{equation}\label{eq:HHL-sign1}
 C_{\mu}[\xx(q-1);q,t] = \sum_{T:\dg(\mu)\rightarrow\mcA_1} 
  (-1)^{\num^-(T)}q^{\inv_{\mu}(T)+\num^+(T)}t^{\maj_{\mu}(T)}\xx_{|T|}. 
\end{equation}
\end{prop}

\begin{example}
A type 1 signed filling $T$ of shape $\mu=(3,3,2)$ 
and its standardization $S$ are shown here:
\[ T=\tableau{  \ov{2} & \ov{3} \\ 
                2 & \ov{1} & \ov{2} \\ 
                1 & \ov{1} & 2 } \qquad
   S=\tableau{  7 & 8 \\
                4 & 3 & 6 \\
                1 & 2 & 5 } \]
The array $\left[\begin{array}{c} 
         \ov{2}\,\ov{3}\,2\,\ov{1}\,\ov{2}\,1\,\ov{1}\,2 \\ 
             7\,8\,4\,3\,6\,1\,2\,5 \end{array}\right]$
shows how $\rw(T)$ is relabeled to become $\rw(S)$. 
$T$ contributes a term $(-1)^5 q^{1+3}t^{7}x_1^3x_2^4x_3^1$
to~\eqref{eq:HHL-sign1}.
\end{example}

For the transform involving $t$, we use this totally ordered alphabet:
\[ \mcA_2=\{1 <_2 2 <_2 \cdots <_2 N <_2 \ov{N} <_2 \cdots
    <_2 \ov{2} <_2 \ov{1}\}. \]
A \emph{type 2 signed filling of shape $\mu$} is any function
$T:\dg(\mu)\rightarrow\mcA_2$. All preceding definitions carry over
to this setting with $<_2$ replacing $<_1$.

\begin{prop}[Equation~(41) in~\cite{HHL-mac}]\label{prop:HHL-sign2}
For all $\mu\in\Par(n)$,
\begin{equation}\label{eq:HHL-sign2}
 C_{\mu}[\xx(t-1);q,t] = \sum_{T:\dg(\mu)\rightarrow\mcA_2} 
  (-1)^{\num^-(T)}q^{\inv_{\mu}(T)}t^{\maj_{\mu}(T)+\num^+(T)}\xx_{|T|}. 
\end{equation}
\end{prop}

\begin{example}
A type 2 signed filling $T$ of shape $\mu=(3,3,2)$ 
and its standardization $S$ are shown here:
\[ T=\tableau{  \ov{2} & \ov{3} \\ 
                2 & \ov{1} & \ov{2} \\ 
                1 & \ov{1} & 2 } \qquad
   S=\tableau{  6 & 4 \\
                2 & 8 & 5 \\
                1 & 7 & 3 } \]
The array $\left[\begin{array}{c} 
         \ov{2}\,\ov{3}\,2\,\ov{1}\,\ov{2}\,1\,\ov{1}\,2 \\ 
             6\,4\,2\,8\,5\,1\,7\,3 \end{array}\right]$
shows how $\rw(T)$ is relabeled to become $\rw(S)$. 
$T$ contributes a term $(-1)^5 q^{2}t^{6+3}x_1^3x_2^4x_3^1$
to~\eqref{eq:HHL-sign2}.
\end{example}

Using compression of signed fillings (relative to $<_1$ or $<_2$),
we easily deduce the following $M_{\al}$-expansions.

\begin{prop}\label{prop:HHL-sign-M}
For all $\mu\in\Par(n)$ and $\al\in\Comp(n)$,
\begin{itemize}
\item[(a)] $\displaystyle{C_{\mu}[\xx(q-1);q,t]|_{M_{\al}}=
 \sum_{\substack{T:\dg(\mu)\rightarrow\mcA_1 \\ c(T)=\al}} 
  (-1)^{\num^-(T)}q^{\inv_{\mu}(T)+\num^+(T)}t^{\maj_{\mu}(T)}}$.
\item[(b)] $\displaystyle{C_{\mu}[\xx(t-1);q,t]|_{M_{\al}}=
\sum_{\substack{T:\dg(\mu)\rightarrow\mcA_2 \\ c(T)=\al}} 
   (-1)^{\num^-(T)}q^{\inv_{\mu}(T)}t^{\maj_{\mu}(T)+\num^+(T)}}$. 
\end{itemize}
\end{prop}

Later in this paper, we require a \emph{bijective} comparison
of the $m$-expansion of $C_{\mu}$ (on one hand)
and these $M$-expansions of $C_{\mu}[\xx(q-1)]$ and $C_{\mu}[\xx(t-1)]$
(on the other hand). This is one of the trickiest technical steps
that was omitted in the AI preprint~\cite{P24}. Indeed, at this
precise point, the AI cheated as explained in the Introduction.
We supply the missing details in~\S\ref{sec:main-bij}
and the companion paper~\cite{loehr-mpleth}.

\section{The Algebraic Shadow of the Bijective Proof}
\label{sec:strategy}

The bijective proof of~\eqref{eq:mac-qt} is very elaborate and
is built up from many smaller ingredients. This section outlines
the proof strategy by presenting a
linear-algebraic proof of~\eqref{eq:mac-qt} in a form that
can be converted to a bijective version.

\subsection{Axioms Characterizing $\tilde{H}_{\mu}$}
\label{subsec:axioms-for-Hmu}

In~\cite{HHL-mac}, the authors prove that the combinatorial polynomials
$C_{\mu}[\xx;q,t]$ satisfy the following axioms known to characterize the
modified Macdonald polynomials $\{ \tilde{H}_{\mu}: \mu\in\Par(n)\}$.

\begin{itemize}
\item{} [symmetry] $C_{\mu}$ is in $\Sym^n$.
\item{} [normalization] The coefficient of $m_{(n)}$ in $C_{\mu}$ is $1$.
\item{} [$q$-triangularity] The plethystic transform $C_{\mu}[\xx(q-1);q,t]$
 is an $\F$-linear combination of $m_{\la}$ for partitions $\la$ 
 satisfying $\la\unlhd \mu'$.
\item{} [$t$-triangularity] The plethystic transform $C_{\mu}[\xx(t-1);q,t]$
 is an $\F$-linear combination of $m_{\la}$ for partitions $\la$ 
 satisfying $\la\unlhd \mu$.
\end{itemize}

Given that $\{ C_{\mu}(\xx;q,t): \mu\in\Par(n) \}$ satisfies these axioms, it 
readily follows that the indexed family $\{ C_{\mu'}(\xx;t,q): \mu\in\Par(n)\}$
also satisfies the same axioms. We could reach the desired conclusion
$C_{\mu}(\xx;q,t)=C_{\mu'}(\xx;t,q)$ if we knew that \emph{only one}
such indexed family could possibly satisfy all axioms. This uniqueness
result is not too hard to prove algebraically by combining the two 
triangularity conditions with the normalization axiom. But to translate
this argument into a fully bijective proof, we need a very particular technical
rewriting of the uniqueness proof, which is presented in the rest of this 
section.  The main construction implements every step of this 
rewritten version using specific bijections and involutions.

\subsection{The Linear Relation Matrix $A_{\mu}$}
\label{subsec:A_mu}

Throughout the entire discussion, we choose one particular
partition $\mu$ of $n$ that is held fixed.  Below,
we need various vectors and matrices whose rows and columns are 
indexed by partitions in $\Par(n)$. We always order partitions
in decreasing lexicographic order, so 
$(n)$ comes first and $(1,1,\ldots,1)$ comes last. 

Let $C$ be the transition matrix $\trmat{\id}{\tilde{H}}{m}$,
so the entry in row $\la$, column $\nu$ is $C_{\nu}|_{m_{\la}}$,
and the $\nu$th column of $C$ is $[C_{\nu}]_m$.
Let $\vv=[C_{\mu}]_m$ and $\vv'=[C_{\mu'}(\xx;t,q)]_m$,
so $\vv'$ is a column vector whose entry in row $\la$
is $C_{\mu'}(\xx;t,q)|_{m_{\la}}$. Let $\zz=\vv-\vv'$.
Define $P_z:\Sym^n\rightarrow\Sym^n$ by $P_z(f)=f[\xx(z-1)]$.
The entry in row $\la$, column $\nu$ of
$\trmat{P_z}{m}{m}$ is $m_{\nu}[\xx(z-1)]|_{m_{\la}}$.
Below, we replace the formal variable $z$ by $t$ or $q$.

The core idea of the proof is this.
The triangularity axioms for $C_{\mu}(\xx;q,t)$ yield
a list of linear functionals on $\Sym^n$ that send $C_{\mu}$
to zero. Meanwhile, the normalization axiom gives one more
linear relation that sends $C_{\mu}$ to $1$.
These linear functionals have the same effect on $C_{\mu'}(\xx;t,q)$.
If we know enough linear relations, then we can invert their effect
and conclude that $C_{\mu}(\xx;q,t)=C_{\mu'}(\xx;t,q)$.

To implement this idea in matrix notation, we define a matrix $A_{\mu}$
that has the following rows.
\begin{itemize}
\item For each $\la>_{\lex}\mu$, row $\la$ of $A_{\mu}$ 
 is row $\la$ of $\trmat{P_t}{m}{m}$.
\item Row $\mu$ of $A_{\mu}$ is $[1\ 0\ 0\ \cdots\ 0]$,
 where the $1$ occurs in the column indexed by $(n)$.
\item For each $\la<_{\lex}\mu$, row $\la$ of $A_{\mu}$
 is row $\la'$ of $\trmat{P_q}{m}{m}$.
\end{itemize}

Each row of $A_{\mu}$ implements a particular linear functional
on $\Sym^n$, which acts on $f\in\Sym^n$ by left-multiplying $[f]_m$
by the given row. In more detail:
\begin{itemize}
\item For each $\la>_{\lex}\mu$, the entry in row $\la$ of $A_{\mu}\cdot [f]_m$ 
 is $f[\xx(t-1)]|_{m_{\la}}$.
\item The entry in row $\mu$ of $A_{\mu}\cdot[f]_m$ is $f|_{m_{(n)}}$.
\item For each $\la<_{\lex}\mu$, the entry in row $\la$ of $A_{\mu}\cdot[f]_m$
 is $f[\xx(q-1)]|_{m_{\la'}}$.
\end{itemize}

For any $\nu\in\Par(n)$, apply the preceding
remarks to $f=C_{\nu}$.  The axioms for $C_{\nu}$
imply the following special structural features of the column
vector $\vv_{\nu}=A_{\mu}\cdot[C_{\nu}]_m$.
\begin{itemize}
\item Suppose $\la>_{\lex}\mu$ and $\la>_{\lex}\nu$.
 Then $\la\leq_{\lex}\nu$ is false, so $\la\unlhd\nu$ is false,
 so the coefficient of $m_{\la}$ in $C_{\nu}[\xx(t-1)]$ is zero.
 This means $\vv_{\nu}$ has a zero in row $\la$.
\item Suppose $\la=\mu$. By the normalization axiom for $C_{\nu}$,
 $\vv_{\nu}$ has a $1$ in row $\mu$.
\item Suppose $\la<_{\lex}\mu$ and $\la<_{\lex}\nu$.
 Then $\la\geq_{\lex}\nu$ is false, so $\la\unrhd\nu$ is false,
 so $\la'\unlhd \nu'$ is false, so the coefficient of $m_{\la'}$ 
 in $C_{\nu}[\xx(q-1)]$ is zero.
 This means $\vv_{\nu}$ has a zero in row $\la$.
\end{itemize}

To visualize all this information, introduce the matrix $L_{\mu}=A_{\mu}C$.
The previous remarks show that $L_{\mu}$ has two trapezoidal regions
filled with zeroes, as illustrated in Figure~\ref{fig:Lmu} in the 
particular case $\mu=(2,2,2)$.
In fact, certain starred entries must also be zero, such as the
entry in row $\la=(3,3)$, column $\nu=(4,1,1)$. The uniqueness proof 
does not need these extra linear relations, but the proof 
(given in~\cite{HHL-mac}) that $\{C_{\mu}:\mu\in\Par(n)\}$ satisfies the 
axioms must check them.

\begin{figure}[h]
{\small \[ \bbmatrix{
 ~         & 6 & 51 & 42 & 411 & 33 & 321 & 3111 & 222 & 2211 & 21111 & 111111
\cr 6      & * & 0 & 0 & 0 & 0 & 0 & 0 & 0 & 0 & 0 & 0
\cr 51     & * & * & 0 & 0 & 0 & 0 & 0 & 0 & 0 & 0 & 0
\cr 42     & * & * & * & 0 & 0 & 0 & 0 & 0 & 0 & 0 & 0
\cr 411    & * & * & * & * & 0 & 0 & 0 & 0 & 0 & 0 & 0
\cr 33     & * & * & * & * & * & 0 & 0 & 0 & 0 & 0 & 0
\cr 321    & * & * & * & * & * & * & 0 & 0 & 0 & 0 & 0
\cr 3111   & * & * & * & * & * & * & * & 0 & 0 & 0 & 0
\cr 222    & 1 & 1 & 1 & 1 & 1 & 1 & 1 & 1 & 1 & 1 & 1
\cr 2211   & 0 & 0 & 0 & 0 & 0 & 0 & 0 & 0 & * & * & *
\cr 21111  & 0 & 0 & 0 & 0 & 0 & 0 & 0 & 0 & 0 & * & *
\cr 111111 & 0 & 0 & 0 & 0 & 0 & 0 & 0 & 0 & 0 & 0 & *
 } \] }
\caption{Structure of the matrix $L_{(2,2,2)}$.}
\label{fig:Lmu}
\end{figure}

Since $\vv$ is column $\mu$ of $C$,
the special case $\nu=\mu$ of the preceding items
shows that $A_{\mu}\vv$ simplifies to the column
vector $\ee_{\mu}$ that has a $1$ in row $\mu$ and $0$s elsewhere.
We claim $A_{\mu}\vv'=\ee_{\mu}$ as well.
First, if $\la>_{\lex}\mu$, then $\la\unlhd\mu$ is false as seen above,
so $\la\unlhd \mu''$ is false. Therefore $C_{\mu'}[\xx(t-1);t,q]|_{m_{\la}}=0$
by the $q$-triangularity axiom for $C_{\mu'}$ with $q$ and $t$ switched.
Second, $C_{\mu'}(\xx;t,q)|_{m_{(n)}}=1$ by the normalization axiom.
Third, if $\la<_{\lex}\mu$, then $\la'\unlhd\mu'$ is false as seen above,
so $C_{\mu'}[\xx(q-1);t,q]|_{m_{\la'}}=0$ 
by the $t$-triangularity axiom for $C_{\mu'}$ with $q$ and $t$ switched.
We conclude finally that $A_{\mu}\zz=\ee_{\mu}-\ee_{\mu}=\zv.$

\subsection{Inverting the Action of $A_{\mu}$}
\label{subsec:delicate-invert}

So far, given that $\{C_{\mu}:\mu\in\Par(n)\}$ satisfies the
Macdonald axioms, we deduced a linear-algebraic proof that
$A_{\mu}C=L_{\mu}$ and $A_{\mu}\zz=\zv$. 
Bijective versions of these statements will be proved later.
Our goal is to show that $\zz=\zv$.

In order to reach this goal via explicit bijections,
we must apply the inverse of $A_{\mu}$ to $A_{\mu}\zz=\zv$
in a very particular way. Recall from linear algebra
that if $A$ is any square invertible $p\times p$ matrix over a field,
there is an explicit formula for $A^{-1}$ involving determinants.
Let $\adj(A)$ be the \emph{classical adjoint} of $A$, whose $i,j$-entry
is $(-1)^{i+j}$ times the determinant of the matrix obtained
by erasing row $j$ and column $i$ of $A$.  Whether or not $A$
is invertible, we have $A\adj(A)=\det(A)I_p =\adj(A)A$. 
If $\det(A)\neq 0$, we conclude that $A^{-1}=\det(A)^{-1}\adj(A)$.

Left-multiplying $A_{\mu}\zz=\zv$ by $\adj(A)$, we arrive at
\begin{equation}\label{eq:det-cond}
 \det(A_{\mu})\zz=\zv. 
\end{equation}
Here we encounter another barrier obstructing the completion
of the bijective proof.  In general, algebraic division by a scalar 
(such as $\det(A_{\mu})$) cannot automatically be translated into
a bijective construction. However, the AI's preprint~\cite{P24}
makes the very novel observation that ``bijective division''
is indeed possible for certain scalars in $\F$, namely those satisfying a 
hypothesis we call the \emph{exposed unit condition} 
(see~\S\ref{subsec:exposed-unit}). 
Although $\det(A_{\mu})$ may satisfy this hypothesis, I have been 
unable to find a bijective proof of this condition. To continue, 
yet another unexpected trick is needed.

We make this chain of deductions starting from~\eqref{eq:det-cond},
where $C=\trmat{\id}{\tilde{H}}{m}$ as before:
\begin{align*}
 \det(A_{\mu})\zz &= \zv, \\
 \det(C)\det(A_{\mu})\zz &= \zv, \\
 \det(A_{\mu})\det(C)\zz &= \zv, \\
 \det(A_{\mu}C)\zz &= \zv, \\
 \det(L_{\mu})\zz &= \zv.
\end{align*}
From the pattern of zeroes in $L_{\mu}$, it is routine to check
that $\det(L_{\mu})$ is the product of the entries of $L_{\mu}$
on the main diagonal (cf. Figure~\ref{fig:Lmu}). Thus, we finally arrive at
\[ \prod_{\nu:\,\nu>_{\lex}\mu} L_{\mu}(\nu,\nu)
   \prod_{\nu:\,\nu<_{\lex}\mu} L_{\mu}(\nu,\nu)\zz = \zv. \]
For $\nu>_{\lex}\mu$, the factor $L_{\mu}(\nu,\nu)$ 
is $C_{\nu}[\xx(t-1)]|_{m_{\nu}}$.
For $\nu<_{\lex}\mu$, $L_{\mu}(\nu,\nu)$ 
is $C_{\nu}[\xx(q-1)]|_{m_{\nu'}}$.
Most remarkably, the involutions in~\cite{HHL-mac} lead to bijective proofs
that each factor mentioned here satisfies the exposed unit condition
(see~\S\ref{sec:invo-HHL}).
Thus, we may bijectively cancel these factors one at a time, arriving
at the ultimate conclusion $\zz=\zv$.

\section{General Infrastructure for Bijective Proofs}
\label{sec:bij-infra}

In~\S\ref{subsec:comb-scalar}---\S\ref{subsec:comb-mat},
we review the general theory of bijective matrix algebra
developed in~\cite{LM-bij}. We only summarize the terminology and
results needed here, referring the reader to~\cite{LM-bij} for full proofs.
The main point is to develop convenient notation for manipulating
and assembling bijections and involutions, especially in a linear-algebraic
setting. Some new results based partly on the AI's ideas~\cite{P24}
appear in~\S\ref{subsec:bij-div} and~\S\ref{subsec:exposed-unit}.

\subsection{Combinatorial Scalars}
\label{subsec:comb-scalar}

A \emph{combinatorial scalar} is a finite
set $S$ in which each object $x\in S$ has a \emph{sign} $\sgn_S(x)$ and
a \emph{weight} $\wt_S(x)$. In our applications, $\wt_S(x)$ is 
a monomial such as $q^it^j$ or $z^k$, where $i,j,k\in\Z$.

We use the following operations on combinatorial scalars $S$ and $T$.
\begin{itemize}
\item \emph{Combinatorial Sum:} $S+T$ is the disjoint union of sets $S$ and $T$,
 with signs and weights inherited from $S$ and $T$.
\item \emph{Combinatorial Product:} 
 $S\cdot T$ is the Cartesian product $S\times T$,
 with $\sgn((x,y))=\sgn_S(x)\sgn_T(y)$ and $\wt((x,y))=\wt_S(x)\wt_T(y)$
 for $x\in S$ and $y\in T$.
\item \emph{Sign Flipping:} $-S$ is the set $S$ with the same weights
 as before and new sign function $\sgn_{-S}(x)=-\sgn_S(x)$ for $x\in S$.
\item \emph{Weight Shifting:} $q^at^bS$ is the set $S$ with the same 
 signs as before and new weight function $\wt_{q^at^bS}(x)=q^at^b\wt_S(x)$
 for $x\in S$.
\item \emph{Generating Function:} We write $\GF(S)=\sum_{x\in S} \sgn(x)\wt(x)$.
\end{itemize}
Sums and products of finitely many combinatorial scalars are defined similarly.

Given combinatorial scalars $S$ and $T$ and functions $f:S\rightarrow T$,
$g:S\rightarrow S$, we make the following definitions.
\begin{itemize}
\item $S$ is \emph{fully-cancelled} if for each weight $w_0$,
 all objects in $S$ of weight $w_0$ have the same sign.
\item $f$ is \emph{weight-preserving} (abbreviated WP) if
$\wt_T(f(x))=\wt_S(x)$ for all $x\in S$. 
\item $f$ is \emph{sign-preserving} (abbreviated SP) if
$\sgn_T(f(x))=\sgn_S(x)$ for all $x\in S$.
\item The set of \emph{fixed points} of $g$ is $\Fix(g)=\{x\in S: g(x)=x\}$.
\item $g$ is \emph{sign-reversing} (abbreviated SR) if
 for all $x\in S$, either $g(x)=x$ or $\sgn_S(g(x))=-\sgn_S(x)$.
\item $g$ is an \emph{involution} if $g(g(x))=x$ for all $x\in S$.
\item $S\stackrel{f}{\bij} T$ means $f$ is a SPWP bijection we have explicitly
 constructed (as opposed to 
 an unspecified bijection that is only known to exist).
\item $S\stackrel{g,g_0}{\red} T$ means $g$ is a SRWP involution
 and $g_0:\Fix(g)\rightarrow T$ is a SPWP bijection where both $g$ and
 $g_0$ have been explicitly constructed.
\end{itemize} 

We write $S\bij T$ or $S\red T$ when the functions $f,g,g_0$ are clear
from context. This streamlined notation is essential in complex settings
where there may be dozens of auxiliary bijections and involutions being
combined, and it would be impractical to give separate names to all of them.
Even when names are omitted, the notation can only be used when we have
constructed a specific map for each step.

The concepts introduced so far obey basic rules analogous to the laws
of algebra that involve equality, addition, and multiplication.
For example, $\bij$ and $\red$ are transitive, and combinatorial
sums and products are commutative, associative, and obey the distributive
laws. The combinatorial analogue of the number zero is the empty set
$\emptyset$. Similarly, the number $1$ corresponds to a one-element
set $\{1\}$ with $\sgn(1)=1$ and $\wt(1)=1$.

\subsection{Confluence Lemma}
\label{subsec:confluence}

Let $S,T,U$ be combinatorial scalars.
If $S\red T$ and $T\red U$, then $S\red U$ ($\red$ is transitive).
If instead $S\red T$ and $S\red U$, how are $T$ and $U$ related?
The next crucial result~\cite[Lemma~17]{LM-bij} answers this question
in the case where $U$ is fully cancelled. The proof relies on the 
same idea as the Garsia--Milne Involution Principle~\cite{GM-invo},
namely building a new map by alternately applying two given involutions.

\begin{lemma}[Confluence Lemma]
Suppose $S,T,U$ are combinatorial scalars such that
$S\stackrel{f,f_0}\red T$ and $S\stackrel{g,g_0}\red U$
and $U$ is fully cancelled. Then $T\stackrel{h,h_0}\red U$
where the maps $h,h_0$ are determined canonically from $f,f_0,g,g_0$.
\end{lemma}
\begin{proof}
Replacing $T$ by $f_0^{-1}(T)$ and $U$ by $g_0^{-1}(U)$,
we may assume without loss of generality that $T=\Fix(f)\subseteq S$
and $U=\Fix(g)\subseteq S$. Since all maps must preserve weights,
we can further assume that all objects in $S$ have the same weight
by restricting $f$ and $g$ to the subset of $x\in S$ with a given weight.
After this restriction, it follows that all objects in $U$ have
the same sign.

Consider the undirected graph with vertex set $S$ and the following edges.
For each $x\in S$ not fixed by $f$, make an \emph{$f$-edge} joining
$x$ and $f(x)$. For each $y\in S$ not fixed by $g$, make a \emph{$g$-edge}
joining $y$ and $g(y)$. Each vertex outside $T\cup U$
has exactly one incident $f$-edge and one incident $g$-edge, since $f$
and $g$ are involutions. Vertices in $T\cap U$ are isolated.
Each vertex in $T\setminus U$ has exactly one outgoing edge (a $g$-edge).
Each vertex in $U\setminus T$ has exactly one outgoing edge (an $f$-edge).

Given $t\in T$, there exists a unique maximal path through the graph
starting at $t$, obtained by alternately applying $g$ and then $f$ 
repeatedly. The path must be finite since $S$ is finite.  
The path can only end by reaching some $u\in U$ after an
even number of steps (possibly zero steps) 
or by reaching some $t'\in T$ after an odd number of steps. 
In the even case, define $h(t)=t$ and $h_0(t)=u$. Note $\sgn(u)=\sgn(t)$
since the path has even length and each step flips the sign.
In the odd case, define $h(t)=t'$, which has $\sgn(t')=-\sgn(t)$.
Note that $h(t')=t$ since the unique path from $t$ to $t'$ is
also the unique path from $t'$ to $t$. 

On the other hand, given any $u\in U$, follow the unique maximal path through
the graph starting from $u$ by alternately applying $f$ and then $g$.
This path \emph{cannot} end back in $U$ after an odd number of steps,
because all objects in $U$ have the same sign. Thus it must reach
some $t\in T$, which therefore must be the unique member of $T$
such that $h_0(t)=u$. We conclude $h$ is an involution and
$h_0:\Fix(h)\rightarrow U$ is a bijection.
\end{proof}

We frequently apply the Confluence Lemma taking $U=\emptyset$, which
is fully cancelled. In detail, if $S\red T$ and $S\red\emptyset$,
then $T\red\emptyset$.

\subsection{Combinatorial Matrices}
\label{subsec:comb-mat}

Let $I$ and $J$ be finite indexing sets.
A \emph{combinatorial matrix of size $I\times J$} is an array
$A=[A(i,j):i\in I,j\in J]$ where each $A(i,j)$ is a combinatorial
scalar. We define the following operations on combinatorial matrices.
Here, $A,B,C$ are combinatorial matrices where $A$ and $B$ have
size $I\times J$, $C$ has size $J\times K$, and $r$ is a combinatorial scalar.
These definitions use the combinatorial sum and product operations
on combinatorial scalars.
\begin{itemize}
\item \emph{Matrix Equivalence:} $A\bij B$ means $A(i,j)\bij B(i,j)$
 for all $i,j$.
\item \emph{Matrix Reduction:} $A\red B$ means $A(i,j)\red B(i,j)$
 for all $i,j$.
\item \emph{Matrix Sum:} $A+B$ is the $I\times J$ combinatorial matrix with
 $i,j$-entry $A(i,j)+B(i,j)$.
\item \emph{Scalar Multiple:} $rA$ is the $I\times J$ combinatorial matrix
 with $i,j$-entry $rA(i,j)$.
\item \emph{Matrix Product:} $AC$ is the $I\times K$ combinatorial matrix
 with $i,k$-entry $\sum_{j\in J} A(i,j)C(j,k)$.
\item \emph{Identity Matrix:} $\Id_I$ is the $I\times I$ combinatorial
 matrix where each $i,i$-entry is $\{1\}$ (with $\sgn(1)=1$, $\wt(1)=1$)
 and each $i,j$-entry is $\emptyset$ for $i\neq j$ in $I$.
\item \emph{Generating Function:} $\GF(A)$ is the ordinary $I\times J$
 matrix with $i,j$-entry $\GF(A(i,j))$.
\end{itemize}
Most rules of matrix algebra, including the vector space axioms for
column vectors, have analogues in this setting. See~\cite[Sec. 3]{LM-bij}
for a detailed listing. Here we mention a few results that we often need.
Assume $A,B,C$ have sizes given above, and $D$ is $K\times L$.
Then combinatorial matrix multiplication is associative: $(AC)D\equiv A(CD)$. 
If $A\red B$, then $AC\red BC$ (and similarly for left-multiplying by
a matrix).  If $\vv$ is a combinatorial column 
vector with rows indexed by $I$, then $\Id_I\vv\equiv \vv$.

The next two definitions assume $A$ is an $m\times m$ matrix
with rows and columns indexed by $[m]$. The definitions extend
to the case of an $I\times I$ matrix where $I$ is a totally ordered
$m$-element set. In our application, $I$ is $\Par(n)$ totally ordered
by $\geq_{\lex}$.
\begin{itemize}
\item \emph{Combinatorial Determinant:} Define the combinatorial scalar
\[ \det(A)=\sum_{w\in S_m} \sgn(w)A(w(1),1)A(w(2),2)\cdots A(w(m),m). \]
\item \emph{Combinatorial Adjoint:} Define
 $\adj(A)$ to be the $m\times m$ combinatorial matrix with
 $i,j$-entry $(-1)^{i+j}\det(A[j|i])$, where $A[j|i]$ is obtained from
 $A$ by deleting row $j$ and column $i$. 
\end{itemize}
In more detail, $\det(A)$ is the signed weighted set whose members 
are lists $(w,a_1,a_2,\ldots,a_m)$, where $w\in S_m$ and
$a_i\in A(w(i),i)$ for $i=1,2,\ldots,m$. This list has sign
$\sgn(w)\sgn(a_1)\cdots\sgn(a_m)$ and weight 
$\wt(a_1)\wt(a_2)\cdots\wt(a_m)$. The entries of $\adj(A)$ can
be described similarly, though~\cite[Sec.~5, Def.~39]{LM-bij} 
presents a streamlined version that simplifies bookkeeping later.
Here are the key results about these concepts.

\begin{prop}\label{prop:det-adj}
For all $I\times I$ combinatorial matrices $A$ and $B$:
\begin{itemize}
\item[(a)] \cite[Lemma~33]{LM-bij} If $A\red B$, then $\det(A)\red\det(B)$.
\item[(b)] \cite[Theorem~34]{LM-bij} $\det(AB)\red\det(A)\det(B)$.
\item[(c)] \cite[Lemma~40]{LM-bij} $\adj(A)A\red \det(A)\Id_I$.
\end{itemize} 
\end{prop}

\subsection{Bijective Division via Geometric Series}
\label{subsec:bij-div}

Intuitively, the algebraic steps of addition and multiplication
are easy to convert into bijective proofs, while subtraction and
especially division present greater challenges. This section
describes a scenario where bijective division is possible.
Roughly speaking, we invert certain combinatorial scalars by
writing them in the form $1-H$ and invoking the formal geometric
series identity $\frac{1}{1-H}=1+H+H^2+\cdots+H^m+\cdots$.
We model the right side as the set of lists (of any finite length)
where each list entry comes from the set $H$.

To implement this idea, we need to generalize the concepts from earlier
in this section to allow combinatorial scalars that might be infinite
sets. We impose the following technical condition of \emph{local finiteness}
on all such scalars $S$: for every possible weight, the set of $x\in S$
having that weight must be finite. Nearly all results discussed so far
(most notably the Confluence Lemma) extend to this setting with the same 
proofs. The main exceptions are that the generating function of a locally
finite set may not converge (even in the sense of formal power series),
and the combinatorial product of two locally finite sets may no longer be 
locally finite. For example, consider $S=\Z$ with $\sgn(m)=+1$ and
$\wt(m)=q^m$ for every integer $m$. The series $\sum_{m\in\Z} q^m$ does
not converge, and $S\cdot S$ is not locally finite because all the pairs
$(m,-m)$ have weight $1$. On the other hand, the product of finitely
many combinatorial scalars where at most one of them is infinite gives
a locally finite result.

With these considerations in hand, we can present a bijective division
result based on the geometric series idea.

\begin{prop}\label{prop:bij-geom-series}
Suppose $S$ is a locally finite combinatorial scalar that can be decomposed 
as $S=1+(-H)$, where all objects in $H$ have weight $q^it^j$ with
$i\geq 0$ and $j\leq 0$ and 
$(i,j)\neq (0,0)$.\footnote{Other sign combinations lead to
the same conclusion; for example, if all weights $q^it^j$ satisfy
$i\geq 0$ and $j\geq 0$ and $(i,j)\neq (0,0)$.}
 Define $\frac{1}{1-H}$ to be the set
of all lists $\yy=(y_1,y_2,\cdots,y_k)$ where $k\geq 0$ and each $y_i\in H$,
with $\sgn(\yy)=\prod_i \sgn(y_i)$ and $\wt(\yy)=\prod_i \wt(y_i)$.
Then $\frac{1}{1-H}$ and $\frac{1}{1-H}\cdot S$ are locally finite, and
\[ \frac{1}{1-H}\cdot S\red\{1\}. \]
\end{prop}
\begin{proof}
To see that $\frac{1}{1-H}$ is locally finite, consider a possible
weight $q^at^b$ for integers $a\geq 0$ and $b\leq 0$. 
There are only finitely many exponent lists
$(i_1,j_1),(i_2,j_2),\ldots,(i_k,j_k)$ where $\sum i_s=a$, $\sum j_s=b$,
$k\geq 0$, and each $(i_s,j_s)$ is a pair of integers satisfying $i_s\geq 0$, 
$j_s\leq 0$, and $(i_s,j_s)\neq (0,0)$. Indeed, since $(0,0)$ cannot be used,
we must have $k\leq a+|b|$ and $0\leq i_s\leq a$ and $0\geq j_s\geq b$ 
for each $s$.  For each such exponent list, there
are at most finitely many lists $\yy=(y_1,y_2,\ldots,y_k)$
with each $y_s\in H$ having weight $q^{i_s}t^{j_s}$.
Letting the exponent list vary over the finitely many possibilities,
we see there are only finitely many objects in $\frac{1}{1-H}$
having weight $q^at^b$. Similar reasoning shows that
$\frac{1}{1-H}\cdot S$ is locally finite.

Objects in the combinatorial product $\frac{1}{1-H}\cdot S$
are pairs $(\yy,s)$ where $\yy=(y_1,y_2,\ldots,y_k)$ is a list
of elements of $H$, and either $s=1$ or $s\in -H$.
In the case $s\in -H$, define $I(\yy,s)=((y_1,\ldots,y_k,s),1)$,
which has the same weight and opposite sign as $(\yy,s)$.
In the case $s=1$ and $k>0$, define $I(\yy,1)=((y_1,\ldots,y_{k-1}),y_k)$,
which has the same weight and opposite sign as $(\yy,s)$.
In the case $s=1$ and $k=0$, define $I((),1)=((),1)$
and $I_0((),1)=1$, where $()$ denotes the empty list.
Clearly $I$ is an involution, so 
$\frac{1}{1-H}\cdot S\stackrel{I,I_0}\red \{1\}$.
\end{proof}

\subsection{Exposed Unit Theorem}
\label{subsec:exposed-unit}

The idea of bijective inversion of $q$-series via geometric series
has appeared before~\cite{joichi-stanton}. The AI preprint~\cite{P24}
extends this idea to realize bijective division by some very
intimidating polynomials in $q$ and $t$,
as long as the following ``exposed unit criterion'' is satisfied
(as far as I know, this terminology is due to the AI).
 
\begin{definition}\label{def:exp-unit}
A locally finite combinatorial scalar $S$ has an \emph{exposed unit $u$
of weight $q^at^b$} if $u$ is the unique object in $S$ having 
weight $q^at^b$, and every other object in $S$ has weight $q^it^j$ 
where $i\geq a$ and $j\leq b$. (Other sign combinations are possible, 
but we only need this one. In this setting, $\GF(S)$ can be regarded
as an element of the ring of formal Laurent series in formal variables
$q$ and $t^{-1}$, and $\sgn(u)q^at^b$ is the ``leading coefficient''
of $\GF(S)$.)
\end{definition}

\begin{theorem}[Exposed Unit Theorem]\label{thm:exp-unit}
Suppose $S$ and $T$ are combinatorial scalars where $T$ is finite and
$S$ is locally finite with exposed unit $u$ of weight $q^at^b$. 
If $ST\red\emptyset$, then $T\red\emptyset$.
\end{theorem}
\begin{proof}
Let $\epsilon=\sgn(u)$. Define $S'=\epsilon q^{-a}t^{-b}S$,
so the signed weight of $u$ in $S'$ is $1$. After renaming $u$ as $1$,
we may write $S'=1+(-H)$ where $H$ satisfies the hypotheses
of Proposition~\ref{prop:bij-geom-series}. 
Shifting signs and weights in $ST\stackrel{g,g_0}\red\emptyset$
by $\epsilon q^{-a}t^{-b}$ leads to $S'T\stackrel{g,g_0}\red\emptyset$. 
Left-multiplying by $\frac{1}{1-H}$, we get 
\[ \frac{1}{1-H}(S'T)\red\emptyset. \]
(Note that the left side is locally finite since $\frac{1}{1-H}S'$
is locally finite and $T$ is finite.) On the other hand,
\[ \frac{1}{1-H}(S'T) \bij \left(\frac{1}{1-H}S'\right)T \red 1T\bij T. \]
By the Confluence Lemma, $T\red\emptyset$ as needed.
\end{proof}

\begin{remark}
For this construction to work, it is \emph{not} sufficient for the
generating function $\GF(S)$ to have an ``exposed leading term''
of the form $\pm q^at^b$. For example, the geometric series construction
might fail (due to $\frac{1}{1-H}$ not being locally finite) if
$S$ had two oppositely-signed objects of weight $q^at^{b+1}$,
or two positive and one negative object all having weight $q^at^b$.
This subtlety arises when trying to divide by $\det(A_{\mu})$
directly. Algebraic computations for small $\mu$ suggest that
this determinant has an exposed leading term, but at the combinatorial
level this potential exposed unit may not be visible without
some preliminary cancellations. In fact, implementing direct bijective 
division by $\det(A_{\mu})$ is already problematic in the case
$\mu=(2,1,1)$, as described in detail in Example~\ref{ex:det-A211} below.
Most remarkably, the trick of multiplying by the giant
combinatorial scalar $\det(C)$ overcomes this difficulty
by eventually producing a new scalar $\det(L_{\mu})$ with
many factors where exposed units can be located bijectively.
\end{remark}

\subsection{High-Level Outline of the Bijective Proof}
\label{subsec:top-level}

We can now outline the main steps in our bijective proof of the main result.
Fix $\mu\in\Par(n)$. Using positive fillings of partition shapes,
we obtain combinatorial matrices $C=\trmat{\id}{\tilde{H}}{m}$,
$\vv=[C_{\mu}(\xx;q,t)]_m$, $\vv'=[C_{\mu'}(\xx;t,q)]_m$, and $\zz=\vv+(-\vv')$.
In later sections, we define combinatorial matrices 
$\trmat{P_z}{m}{m}$, $A_{\mu}$, $L_{\mu}$ and prove
$A_{\mu}C\red L_{\mu}$ and $A_{\mu}\zz\red\zv$, where $\zv$ is a 
combinatorial column vector with all entries $\emptyset$.
We call this the \emph{main reduction step} of the proof.

Multiplying $A_{\mu}\zz\red\zv$ on the left by $\adj(A_{\mu})$ gives
$\adj(A_{\mu})(A_{\mu}\zz)\red\zv$.  On the other hand, 
Proposition~\ref{prop:det-adj}(c) leads to
\[ (\adj(A_{\mu})A_{\mu})\zz\red (\det(A_{\mu})\Id_{\Par(n)})\zz
   \bij \det(A_{\mu})\zz. \]
Applying the Confluence Lemma to each entry of the vector, we deduce
$\det(A_{\mu})\zz\red\zv$.

If we could reduce the combinatorial scalar $\det(A_{\mu})$ to something
with an exposed unit, then bijective division would immediately yield
$\zz\red\zv$. Not knowing how to do this, we proceed by a more circuitous
route. From $\det(A_{\mu})\zz\red\zv$, we readily deduce
$(\det(A_{\mu})\det(C))\zz\red\zv$. Proposition~\ref{prop:det-adj}(b)
says $\det(A_{\mu}C)\red \det(A_{\mu})\det(C)$, which leads to
$\det(A_{\mu}C)\zz\red\zv$.  Using Proposition~\ref{prop:det-adj}(a)
and $A_{\mu}C\red L_{\mu}$, we also have
$\det(A_{\mu}C)\zz\red\det(L_{\mu})\zz$.
So $\det(L_{\mu})\zz\red\zv$ by the Confluence Lemma.

To finish, our combinatorial description of $L_{\mu}$ 
(provided in~\S\ref{subsec:combmat-Lmu}) implies that
$\det(L_{\mu})$ is a combinatorial product of combinatorial scalars $d_{\nu}$
for all $\nu\in\Par(n)$ other than $\mu$, where each such $d_{\nu}$
has an exposed unit. By Theorem~\ref{thm:exp-unit},
we may bijectively divide by these scalars,
one at a time, finally arriving at $\zz\red\zv$.
Since all entries of $\vv$ and $\vv'$ are positive combinatorial scalars 
(meaning every object in these sets has positive sign), 
$\vv+(-\vv')\red\zv$ immediately implies $\vv\bij\vv'$.
In turn, this means that for each $\la\in\Par(n)$, we have
a bijection from fillings of $\dg(\mu)$ of content $\la$ 
to fillings of $\dg(\mu')$ of content $\la$ that sends
$(\inv_{\mu},\maj_{\mu})$ to $(\maj_{\mu'},\inv_{\mu'})$.

\section{Bijective Proof that $C_{\nu}$ is a Symmetric Polynomial}
\label{sec:bij-symm-Xvars}

Section~10 (Appendix) of~\cite{HHL-mac} proves that Haglund's
combinatorial polynomials $C_{\nu}(\xx;q,t)$ really are symmetric
polynomials in $x_1,x_2,\ldots,x_N$. The proof, which applies more
generally to combinatorially defined LLT polynomials, employs nested
inclusion-exclusion arguments. The AI preprint~\cite[\S24-A]{P24} 
translates these arguments into a recursively defined bijection
that implicitly invokes the Garsia--Milne Involution Principle~\cite{GM-invo}
to handle the inclusion-exclusion steps. This section presents my
distillation and simplification of the AI's result, in what is hoped to
be much-improved exposition. 

Recall $\mcF(\nu,\al)$ is the set of positive fillings of shape
$\nu$ and content $\al=(\al_1,\ldots,\al_N)$ weighted by 
$q^{\inv_{\nu}}t^{\maj_{\nu}}$. We may focus attention on
compositions $\al$ (where any zero parts occur at the end)
by compressing fillings as described in~\S\ref{subsec:pos-fillings}.

\begin{theorem}\label{thm:Xsymm}
For any $\nu\in\Par(n)$ and $\al\in\Comp(n)$ with $\la=\sort(\al)$,
there is an explicit bijection from $\mcF(\nu,\al)$ to $\mcF(\nu,\la)$
that preserves $\Des_{\nu}$, $\maj_{\nu}$, and $\inv_{\nu}$.
\end{theorem}

This theorem follows from the following lemma.

\begin{lemma}\label{lem:Xvars}
For any $\nu\in\Par(n)$ and $\al\in\Comp(n)$ and $a\in [N-1]$,
let $\be$ be $\al$ with the entries in positions $a$ and $a+1$ switched.
There is an explicit bijection from $\mcF(\nu,\al)$ to $\mcF(\nu,\be)$
that preserves $\Des_{\nu}$, $\maj_{\nu}$, and $\inv_{\nu}$.
\end{lemma}

To prove the theorem from the lemma, convert $\al$ to $\la=\sort(\al)$
by repeatedly finding the least position $a$ where $\al_a<\al_{a+1}$
and switching these two entries. This produces a sequence of contents
$\al,\be,\ga,\ldots,\la$. The lemma gives statistic-preserving bijections
\[ \mcF(\nu,\al)\bij \mcF(\nu,\be)\bij \mcF(\nu,\ga)\bij\cdots 
  \bij \mcF(\nu,\la). \]
Compose these bijections to get $\mcF(\nu,\al)\bij \mcF(\nu,\la)$, as needed.

The rest of this section develops tools needed to prove Lemma~\ref{lem:Xvars}.

\subsection{Inversion-Like Statistics on Binary Words}
\label{subsec:inv-like}

To prove Lemma~\ref{lem:Xvars}, we need an auxiliary result that
can be motivated as follows. Consider the set $W=\{a,a+1\}^m$
of all words of length $m$ using the symbols $a$ and $a+1$.
For any $w=w_1w_2\cdots w_m\in W$, the classical inversion statistic $\inv(w)$
is the number of pairs $(i,j)$ with $1\leq i<j\leq m$ and $w_i>w_j$.
The map on $W$ that interchanges the symbols $a$ and $a+1$ and reverses
the whole word is a bijection preserving $\inv$ that exchanges the
frequencies of $a$ and $a+1$. Our goal in this subsection is to
prove a more general result where not all position pairs $(i,j)$ are
allowed to count as inversions.

We need a more elaborate setup for the proof of Lemma~\ref{lem:Xvars}.
Let $D$ be any subset of cells in $\dg(\nu)$. We totally order the
cells of $\dg(\nu)$ and of $D$ using \emph{reading word order}: thus $c<c'$
means cell $c$ is in a higher row than $c'$ in the French diagram
of $\nu$, or $c$ and $c'$ are in the same row with $c$ to the left of $c'$.
We consider the set $W_D$ of all fillings $T:D\rightarrow \{a,a+1\}$. (By 
passing to the reading word of $T$, we could identify the sets $W_D$ and $W$.)
Next, let $I$ be any set of ordered pairs $(c,c')$ where $c,c'\in\dg(\nu)$
and $c<c'$. We call $I$ a \emph{valid inversion template for $D$} if
for any cells $c,d,e\in D$ with $c<d<e$, 
$(c,e)\in I$ implies $(c,d)\in I$ and $(d,e)\in I$.  
For $T\in W_D$, define $\inv_I(T)$ to be the number
of pairs $(c,c')\in I$ such that $c\in D$, $c'\in D$, and $T(c)>T(c')$ 
(which could equally well be phrased as $T(c)=a+1$ and $T(c')=a$). 
For any filling $T$ and symbol $b$, let $n_b=n_b(T)$ 
be the number of occurrences of $b$ in $T$.

\begin{lemma}\label{lem:EDI-invo}
For each $D\subseteq\dg(\nu)$ and valid inversion template $I$ for $D$,
there is an involution $E_{D,I}:W_D\rightarrow W_D$ that preserves $\inv_I$
and interchanges $n_a$ and $n_{a+1}$.
\end{lemma}
\begin{proof}
In this proof, write $a^*=a+1$ and $(a+1)^*=a$.
We give a recursive construction of all the maps $E_{D,I}$ as $D$ and $I$ vary.
Note that if $I$ is valid for $D$ and $D'\subseteq D$, then $I$ is 
valid for $D'$.
If $D=\emptyset$, then $W_D$ consists of a single empty filling,
and we define $E_{D,I}$ to be the identity map on this set.
If $I=\emptyset$, then $\inv_I$ is identically zero, so we may
define $E_{D,I}$ to be the map on $W_D$ that replaces each symbol
$T(c)$ by $T(c)^*$. 
Otherwise, if $T$ has $n_a(T)=n_{a+1}(T)$, then define $E_{D,I}(T)=T$.
For the remaining cases, fix $D=\{c_1<c_2<\cdots<c_m\}$ and assume (for
an induction proof) that involutions $E_{D',I'}$ with the required properties 
have already been defined whenever $|D'|<|D|$ or $D'=D$ and $|I'|<|I|$. 

First consider the case where no $j<m$ satisfies
$(c_j,c_m)\in I$. This means that the last symbol $T(c_m)$ has no effect
on $\inv_I(T)$. Let $D'$ be $D$ with cell $c_m$ deleted.
A filling $T\in W_D$ restricts to a filling $T|_{D'}\in W_{D'}$ by ignoring
cell $c_m$ and its value $T(c_m)$. Recursively define 
\[ E_{D,I}(T)=E_{D',I}(T|_{D'})T(c_m)^*. \]
This formula has the correct effect on $n_a$ and $n_{a+1}$,
and $\inv_I$ is preserved by induction.

The other case is that there exist pairs $(c_j,c_m)\in I$.
Choose the least $j$ with $(c_j,c_m)\in I$.
Let $D''$ be $D$ with both cells $c_j$ and $c_m$ deleted.
Let $I_1$ be $I$ with the pair $(c_j,c_m)$ deleted;
$I_1$ is still a valid inversion template for $D$, by choice of $j$ and $m$.

In the subcase where $T(c_j)=a+1$ and $T(c_m)=a$, define
$T^*=E_{D,I}(T)$ by applying $E_{D'',I}$ to the restriction of $T$ to $D''$
and leaving $T(c_j)$ and $T(c_m)$ unchanged. This has the correct effect
on $n_a$ and $n_{a+1}$. To see why $\inv_I$ is preserved,
first consider $k$ with $j<k<m$. By definition of $I$,
$(c_j,c_k)\in I$ and $(c_k,c_m)\in I$. Whether $T(c_k)$ is $a$ or $a+1$,
exactly one of these pairs contributes to $\inv_I(T)$, and the same
is true for $\inv_I(T^*)$. Any pair $(c_i,c_j)\in I$ with $i<j$ does not
contribute to $\inv_I(T)$ or $\inv_I(T^*)$ since $T(c_j)=a+1=T^*(c_j)$.
The pair $(c_j,c_m)$ contributes to both $\inv_I(T)$ and $\inv_I(T^*)$.
We have already considered all pairs $(c_i,c_m)\in I$ and $(c_j,c_k)\in I$
by choice of $j$.  Thus, $\inv_I(T^*)=\inv_I(T)$, as needed.
Note that by ignoring $(c_j,c_m)$, the same argument shows that
$\inv_{I_1}(T^*)=\inv_{I_1}(T)$.

In the final subcase where $T(c_j)=a$ or $T(c_m)=a+1$, we use an
iteration to compute $T^*=E_{D,I}(T)$. Initially set $T^*=E_{D,I_1}(T)$.
While $T^*(c_j)=a+1$ and $T^*(c_m)=a$, first modify $T^*$ by applying
$E_{D'',I}$ to the restriction of $T^*$ to $D''$; and then apply
$E_{D,I_1}$ again. This loop must terminate in finitely many steps,
since we are alternately applying two involutions 
to elements of the finite set $W_D$ (cf. the proof of the Confluence Lemma).
In particular, since $n_a(T)\neq n_{a+1}(T)$, each application of $E_{D,I_1}$
changes the filling. The same is true each time $E_{D'',I}$ is applied inside
the loop, since $n_a(T^*|_{D''})\neq n_{a+1}(T^*|_{D''})$.
No matter how many loop iterations occur, we apply an odd number of
frequency-switching maps to the initial input $T$. Thus, the final
values of $n_a$ and $n_{a+1}$ are correct. By the previous subcase and 
induction, $\inv_{I_1}$ does not change throughout the update process.
The loop termination condition ensures that $(c_j,c_m)$ does not
contribute to $\inv_I$ of either the initial input $T$ 
or the final output $T^*$. Thus, $\inv_I(T^*)=\inv_I(T)$, as needed.

It is routine to check that all maps defined here are involutions.
\end{proof}

\subsection{An Involution on Binary Fillings Preserving Non-Descents}
\label{subsec:inv-non-des}

The last subcase of the preceding proof uses iteration
of two involutions to eliminate an undesirable property that might occur,
namely: $T^*(c_j)=a+1$ and $T^*(c_m)=a$. The next proof employs the
same idea in more dramatic fashion, to avoid a whole set of bad properties.

Given a cell $c=(i,j)\in\dg(\nu)$, let $c^-=(i-1,j)$ be the cell 
directly below $c$.  For a subset $D$ of $\dg(\nu)$ and filling $T\in W_D$, let 
\[ \Des_D(T)=\{c\in D: c^-\in D\mbox{ and }T(c)=a+1\mbox{ and }T(c^-)=a\}. \]
Let $W_D^{\leq}=\{T\in W_D: \Des_D(T)=\emptyset\}$ 
be the set of \emph{descent-free} fillings of $D$.
For the proof of Lemma~\ref{lem:Xvars}, 
we need involutions with the properties of $E_{D,I}$ that also preserve
the property of being descent-free. Here and below,
we fix $\nu\in\Par(n)$ and take $I$ to be the set $I(\nu)$ of all pairs 
$(c,c')$ where cell $c$ attacks cell $c'$ in $\dg(\nu)$
as defined in~\S\ref{subsec:std-fillings}. 
$I(\nu)$ is readily seen to be a valid inversion template
for every $D\subseteq\dg(\nu)$.

\begin{lemma}\label{lem:FD-invo}
For each $D\subseteq\dg(\nu)$,
there is an involution $F_D:W_D^{\leq}\rightarrow W_D^{\leq}$ 
that preserves $\inv_{I(\nu)}$ and interchanges $n_a$ and $n_{a+1}$.
\end{lemma}
\begin{proof}
Write $I=I(\nu)$ throughout the proof.
Let $H=\{c\in D: c^-\in D\}$ be the set of cells in $D$ that might contain
descents, ordered in reading word order. Start with an input $T\in W_D^{\leq}$.
The algorithm defining $F_D$ uses auxiliary variables $T^*$ and $S$,
where $T^*\in W_D$ and $S\subseteq \Des_D(T^*)$ at all steps.
As a base case, return $F_D(T)=T$ if $T$ has $n_a(T)=n_{a+1}(T)$.

Otherwise, initialize $S=\emptyset$ and $T^*=E_{D,I}(T)$.

While $T^*\not\in W_D^{\leq}$, perform the following two-step loop.
\begin{itemize}
\item \emph{Toggle step}: Find the least $c\in H$
 with $c\in\Des_D(T^*)$. If $c\in S$, remove $c$ from $S$;
 else if $c\not\in S$, place $c$ in $S$. 
\item \emph{Partial exchange step}: 
 Let $D_1$ be $D$ with cells $c$ and $c^-$ removed for all $c\in S$.
 Update $T^*$ by applying $E_{D_1,I}$ to $T^*|_{D_1}$.
\end{itemize}
When the loop ends, return the current value of $T^*$ as $F_D(T)$.

We analyze this algorithm as follows.
After updating $S$ in a toggle step, the new $S$ 
still satisfies $S\subseteq \Des_D(T^*)$.
After updating $T^*$ in a partial exchange step,
the new $T^*$ still satisfies $S\subseteq\Des_D(T^*)$.
Since the cells omitted from $D$ to form $D_1$ have an equal number of $a$s 
and $(a+1)$s in them (as each $c$ contains $a+1$ and each $c^-$ contains $a$),
the new $T^*$ has $n_a$ and $n_{a+1}$ switched compared to the old $T^*$.

As in the previous lemma and the Confluence Lemma proof, 
this loop must terminate (and defines an involution)
since it alternately applies fixed-point free involutions on the
finite set of states $(T^*,S)$ where $T^*\in W_D$ and $S\subseteq\Des_D(T^*)$.
When the loop terminates, the output $T^*$ is in $W_D^{\leq}$.
The set $S$ must be $\emptyset$ before entering the loop and when
the loop terminates. Since the parity of $|S|$ changes in each loop
iteration, the loop must execute an even number of times.
Including the initialization step, we see that
$n_a$ and $n_{a+1}$ get interchanged 
an odd number of times to produce the final output.

Finally, we check that the $T^*$ variable always satisfies
$\inv_{I}(T^*)=\inv_{I}(T)$. This is true initially
by Lemma~\ref{lem:EDI-invo}. In a given partial exchange step,
the contribution to $\inv_{I}$ arising from pairs of cells
in $D_1$ is unchanged by applying $E_{D_1,I}$.
Consider contributions to $\inv_I$ involving pairs $(c,c')\in I$
or $(c',c^-)\in I$ for some $c\in S$ and $c'\in D$. The filling $T^*$ contains
$a+1$ in cell $c$ and $a$ in cell $c^-$ before and after the update in this 
step. By definition of $I(\nu)$, each $c'\in D$ between $c$ and $c^-$ in reading
 word order causes an inversion with $c$ but not $c^-$ if $c'$ contains $a$,
while $c'$ causes an inversion with $c^-$ but not $c$ if $c'$ contains $a+1$.
Thus, the total contribution to $\inv_I$ coming from all such pairs $(c,c')$
and $(c',c^-)$ is unchanged by the update in this step.
Pairs of the form $(c'',c)\in I$ or $(c^-,c'')\in I$ with $c''\in D$
and $c\in S$ contribute no inversions before and after the update.
Thus the partial exchange step does not change $\inv_I(T^*)$.
\end{proof}

\subsection{Proof of Lemma~\ref{lem:Xvars}}
\label{subsec:prove-lemX}

Take $\nu,\al,\be$ as in the statement of Lemma~\ref{lem:Xvars},
and let $T\in\mcF(\nu,\al)$. We map $T$ to a filling in $\mcF(\nu,\be)$
as follows.  Let $D_0=\{c\in\dg(\nu): T(c)\in\{a,a+1\}\}$.
Define $D$ by removing from $D_0$ each pair of cells $c$ and $c^-$ such that 
$c\in D_0$, $c^-\in D_0$, $T(c)=a+1$, and $T(c^-)=a$.
Apply $F_D$ to $T|_D$, leaving the remaining entries of $T$ unchanged.
The new filling $T^*$ does have content $\be$, since the cells omitted from
$D_0$ contain an equal number of $a$s and $(a+1)$s.

To check that $\Des_{\nu}(T^*)=\Des_{\nu}(T)$, we must verify that
for each cell $c\in\dg(\nu)$ with $c^-\in\dg(\nu)$,
$T(c)>T(c^-)$ if and only if $T^*(c)>T^*(c^-)$.
This is clear if $T(c)\not\in\{a,a+1\}$ or $T(c^-)\not\in\{a,a+1\}$,
since changing some occurrences of $a$ to $a+1$ (or vice versa) does not
affect comparisons to symbols not in the set $\{a,a+1\}$.
The result also holds when $T(c)=a+1$ and $T(c^-)=a$,
since the values of $T^*$ in these cells are the same.
Finally, suppose $T(c),T(c^-)\in\{a,a+1\}$ and $T(c)\leq T(c^-)$.
If $c$ and $c^-$ are both in $D$, then $T^*(c)\leq T^*(c^-)$
holds by properties of $F_D$.
If $c\in D_0\setminus D$ and $c^-\in D$,
we must have $T(c)=a=T^*(c)$, so $T^*(c)\leq T^*(c^-)$ holds.
If $c^-\in D_0\setminus D$ and $c\in D$,
we must have $T(c^-)=a+1=T^*(c^-)$, so $T^*(c)\leq T^*(c^-)$ holds.
If $c,c^-\in D_0\setminus D$, then $T^*(c)=T(c)\leq T(c^-)=T^*(c^-)$.
These cases also show that the sets $D_0$ and $D$ computed for $T^*$
match the sets $D_0$ and $D$ computed for $T$. So applying the same
map to input $T^*$ restores $T$, meaning that $T\mapsto T^*$ 
is an involution.

We see similarly that the number of attack inversions is the same
in $T$ and $T^*$, invoking the reasoning from the end of the proof of 
Lemma~\ref{lem:FD-invo} to handle attack inversions involving cells
in $D_0$ but not $D$. It now follows that $\maj_{\nu}(T^*)=\maj_{\nu}(T)$
and $\inv_{\nu}(T^*)=\inv_{\nu}(T)$. 
This finishes the proof of Lemma~\ref{lem:Xvars}.

\section{HHL Involutions on Signed Fillings}
\label{sec:invo-HHL}

We review two involutions from~\cite{HHL-mac} that play a critical
role in verifying that the combinatorial polynomials $C_{\mu}$
satisfy the two triangularity axioms for Macdonald polynomials.
Here, we need these maps to prove $A_{\mu}C\red L_{\mu}$
and to identify exposed units in the factors of $\det(L_{\mu})$
arising from the diagonal entries of $L_{\mu}$.

\subsection{The Involution $\HHL_1$ on Type~1 Fillings}
\label{subsec:invo-HHL1}

Involution $\HHL_1$ (called $\Psi$ in~\cite[Sec. 5.1]{HHL-mac})
acts on all type 1 signed fillings $T$ 
of any shape $\nu\in\Par(n)$ and absolute content $\al$, as follows. 
Look for the least $a>0$ (if it exists) such that there are
cells $u,v\in\dg(\nu)$ with $u$ attacking $v$ and $T(u),T(v)\in\{a,\ov{a}\}$.
If such $a$ exists, choose the last cell $v$ (in reading word order)
and then the last cell $u$ (in reading word order) satisfying the
stated conditions. $\HHL_1$ acts on $T$ by changing the sign of $T(u)$.
This reverses the sign and preserves the $q$-power, $t$-power,
and absolute content used on the right side of~\eqref{eq:HHL-sign1}.
These details are checked in~\cite[Lemma~5.1]{HHL-mac}.

If no such $a$ exists, then $T$ is a fixed point of $\HHL_1$. 
These fixed points are characterized by the condition that no pair
of attacking cells contain entries with the same absolute value.
This condition implies that all entries in the same row of the
diagram have different absolute values. For each $i$, the fixed point $T$
has $\al_1+\cdots+\al_i$ total occurrences of symbols in 
$\{1,\ov{1},\ldots,i,\ov{i}\}$. By the previous remark, each row $j$
could contain at most $\min(\nu_j,i)$ of these occurrences. It follows that
\[ \al_1+\cdots+\al_i\leq\sum_{j\geq 1} \min(\nu_j,i)=\nu_1'+\cdots+\nu_i'
\qquad\mbox{ for all $i\in [N]$.} \]
In particular, if the content of $T$ is a partition $\la$,
then $\la\unlhd\nu'$.

On one hand, \emph{for the particular combinatorial interpretation
\eqref{eq:HHL-sign1}}, we deduce: for all $\la,\nu\in\Par(n)$,
if $\la\unlhd\nu'$ is false, then (type 1 signed fillings of shape $\nu$
and content $\la$)$\red\emptyset$ via $\HHL_1$.

On the other hand, the involution $\HHL_1$ also reduces the set
of type 1 signed fillings of shape $\nu$ and content $\nu'$,
enabling us to find an exposed unit for $C_{\nu}[\xx(q-1)]|_{m_{\nu'}}$.
Consider a fixed point $T$ of $\HHL_1$ of this shape and content.
First, the only way for $T$ to have $\nu_1'$ copies of $\pm 1$ is if
every row of $T$ contains one copy of $\pm 1$. This means that any
rows above row $\nu_2'$ must contain $\pm 1$.
Second, the only way for $T$ to have $\nu_2'$ copies of $\pm 2$ is if
rows $1$ through $\nu_2'$ of $T$ each contain one copy of $\pm 2$.
Continuing similarly, we see that each row $j$ of a fixed point $T$
must contain a permutation of $1,2,\ldots,\nu_j$ with signs attached
to each symbol.

As $T$ ranges over all such fillings, which of these $T$ cause the
$q$-power in~\eqref{eq:HHL-sign1} to be zero? On one hand, for this
to happen, every symbol in $T$ must be negative (barred). On the other 
hand, the lowest row of $T$ must contain $\ov{1},\ov{2},\ldots,\ov{\nu_1}$
in this order or there would be an inversion pair. What happens in row $2$?
The $\ov{1}$ in row $2$ cannot be in a cell attacking the 
cell in row 1, column 1 containing $\ov{1}$,
by definition of $\HHL_1$ fixed points. Thus the $\ov{1}$ in row $2$
must occur in column $1$. Continuing this reasoning, we see that row $2$ of $T$
must contain $\ov{1},\ov{2},\ldots,\ov{\nu_2}$ in this order.
Similarly, each row $j\geq 1$ must contain $\ov{1},\ov{2},\ldots,\ov{\nu_j}$
in this order. The filling $T^*$ satisfying this condition
is the only uncancelled object that could possibly
have $q$-power zero. Upon standardizing relative to $<_1$, we discover
that this object does have $q$-power zero. The $t$-power is also maximized
since every cell above row $1$ is in $\Des_{\nu}(T)$, thanks to the
standardization convention for negative letters. This maximum $t$-power
is readily seen to be $\sum_{i\geq 1} (i-1)\nu_i$.
To summarize, the involution $\HHL_1$ reduces the original collection of
fillings of shape $\nu$ and content $\nu'$ to a smaller collection 
with exposed unit $T^*$ of signed weight $(-1)^n q^0 t^{\sum_i (i-1)\nu_i}$.

\begin{example}\label{ex:exp-unit1}
For $\nu=(4,3,2)$, the critical filling $T^*$ is shown here with
its standardization $S^*$: 
\[ T^*=\tableau{ \ov{1} & \ov{2} \\
                 \ov{1} & \ov{2} & \ov{3} \\
                 \ov{1} & \ov{2} & \ov{3} & \ov{4} } \qquad
   S^*=\tableau{ 3 & 6 \\
                 2 & 5 & 8 \\
                 1 & 4 & 7 & 9 } \]
The $q,t$-weight of this object is $-q^0t^{7}$.
\end{example}

\begin{remark}\label{rem:diag-entry1}
When asked to provide data for this case, Claude Opus 5.5
found this explicit formula for $C_{\nu}[\xx(q-1);q,t]|_{m_{\nu'}}$:
\[ C_{\nu}[\xx(q-1);q,t]|_{m_{\nu'}}
 =\prod_{c\in\dg(\nu)} (q^{\arm(c)+1}-t^{\leg(c)}). \]
I do not know a direct combinatorial proof.
But \emph{after} proving~\eqref{eq:mac-qt}, this formula follows
from the analogous one in Remark~\ref{rem:diag-entry2},
which does have a simple proof.
\end{remark}

\subsection{The Involution $\HHL_2$ on Type~2 Fillings}
\label{subsec:invo-HHL2}

Involution $\HHL_2$ (called $\Phi$ in~\cite[Sec.~5.2]{HHL-mac})
acts on all type 2 signed fillings $T$ 
of any shape $\nu\in\Par(n)$ and absolute content $\al$, as follows. 
If possible, choose the least $a>0$ such that
there is an occurrence of $a$ or $\ov{a}$ higher than row $a$ in $T$.
Act by changing the sign of the earliest occurrence of such a symbol 
in $\rw(T)$. This reverses the sign and preserves the $q$-power, $t$-power,
and absolute content used on the right side of~\eqref{eq:HHL-sign2}.
These details are checked in~\cite[Lemma~5.2]{HHL-mac}.

If no such $a$ exists, $T$ is a fixed point of $\HHL_2$. Such fixed
points must satisfy the following condition: for each $i\in [N]$,
all occurrences of $1,\ov{1},2,\ov{2},\ldots,i,\ov{i}$ in $T$ must
appear somewhere in rows $1$ through $i$ of the diagram.
Thus, $\al_1+\cdots+\al_i\leq\nu_1+\cdots+\nu_i$ for all $i\in [N]$.
In particular, if the content of $T$ is a partition $\la$,
then $\la\unlhd\nu$.

On one hand, \emph{for the particular combinatorial interpretation
\eqref{eq:HHL-sign2}}, we deduce: for all $\la,\nu\in\Par(n)$,
if $\la\unlhd\nu$ is false, then (type 2 signed fillings of shape $\nu$
and content $\la$)$\red\emptyset$ via $\HHL_2$.

On the other hand, the involution $\HHL_2$ also reduces the set
of type 2 signed fillings of shape $\nu$ and content $\nu$,
enabling us to find an exposed unit in $C_{\nu}[\xx(t-1)]|_{m_{\nu}}$.
Consider a fixed point $T$ of $\HHL_2$ where the shape and content
are both $\nu$. Row 1 must contain all $\nu_1$ occurrences of
$1$ and $\ov{1}$, which entirely fill this row. Then row 2 must
contain all $\nu_2$ occurrences of $2$ and $\ov{2}$, which entirely
fill this row. Continuing similarly, we see that for all $i$,
every cell in row $i$ of $T$ must contain $i$ or $\ov{i}$.
As $T$ ranges over all such fillings, how can we maximize the
$t$-power in~\eqref{eq:HHL-sign2}? The highest power we might 
possibly see would occur if every cell above row $1$ were in
$\Des_{\nu}(T)$ and all entries of $T$ were positive.
There is a unique fixed point satisfying the second condition,
obtained by putting all $i$s in each row $i$. And this fixed
point also satisfies the first condition, so there is a unique
object $T^*$ achieving the maximum. Standardizing this object, we
see that this object also has $q$-power zero. The maximum $t$-power
is readily seen to be $n+\sum_{i\geq 1} (i-1)\nu_i=\sum_{i\geq 1} i\nu_i$.
Thus, the involution $\HHL_2$ reduces the original collection of
fillings of shape and content $\nu$ to a smaller collection 
with exposed unit $T^*$ of signed weight $+q^0 t^{\sum_i i\nu_i}$.

\begin{example}\label{ex:exp-unit2}
For $\nu=(4,3,2)$, the critical filling $T^*$ is shown here with
its standardization $S^*$:
\[ T^*=\tableau{ 3 & 3  \\
                 2 & 2 & 2  \\
                 1 & 1 & 1 & 1 } \qquad
   S^*=\tableau{ 8 & 9 \\
                 5 & 6 & 7 \\
                 1 & 2 & 3 & 4 } \]
The $q,t$-weight of this object is $+q^0t^{16}$.
\end{example}

\begin{remark}\label{rem:diag-entry2}
When asked to provide data for this case, 
Claude Opus 5.5 discovered this explicit formula:
\[ C_{\nu}[\xx(t-1);q,t]|_{m_{\nu}}
 =\prod_{c\in\dg(\nu)} (t^{\leg(c)+1}-q^{\arm(c)}). \]
The proof is straightforward given the prescribed structure
of $\HHL_2$ fixed points when the shape and content are both $\nu$.
Each cell $c$ with a positive entry contributes $t^{\leg(c)+1}$ 
to the signed weight by causing a descent in the cell above it.
Each cell $c$ with a negative entry contributes $-q^{\arm(c)}$
to the signed weight by creating inversion pairs or triples
with cells to its right in the same row.
\end{remark}

\subsection{The Combinatorial Matrix $L_{\mu}$}
\label{subsec:combmat-Lmu}

Here we define the combinatorial matrix $L_{\mu}$ that 
turns out to be a reduced version of $A_{\mu}C$ (as will be proved later).
For $\nu,\la\in\Par(n)$, let $\mcF_1(\nu,\la)$ be the set of type 1
signed fillings of shape $\nu$ and absolute content $\la$, with
signs and $q,t$-weights as specified in~\eqref{eq:HHL-sign1}.
Define $\mcF_2(\nu,\la)$ similarly, using type 2 signed fillings
with signs and weights in~\eqref{eq:HHL-sign2}.
The SRWP involutions $\HHL_1$ and $\HHL_2$ act on these sets of fillings.
The generating function for $\mcF_1(\nu,\la)$ 
(or for the set of $\HHL_1$-fixed points inside this set)
is $C_{\nu}[\xx(q-1);q,t]|_{m_{\la}}$.
The generating function for $\mcF_2(\nu,\la)$ 
(or for the set of $\HHL_2$-fixed points inside this set)
is $C_{\nu}[\xx(t-1);q,t]|_{m_{\la}}$.

For $\la,\nu\in\Par(n)$, define the entry $L_{\mu}(\la,\nu)$ by these cases:
\begin{itemize}
\item For $\la>_{\lex}\mu$, the entry in row $\la$, column $\nu$ of 
 $L_{\mu}$ is the set of $\HHL_2$-fixed points in $\mcF_2(\nu,\la)$.
\item The entry in row $\mu$, column $\nu$ of $L_{\mu}$ is the
 filling of $\dg(\nu)$ with all $1$s, which has signed weight $+1$.
\item For $\la<_{\lex}\mu$, the entry in row $\la$, column $\nu$ of 
 $L_{\mu}$ is the set of $\HHL_1$-fixed points in $\mcF_1(\nu,\la')$.
\end{itemize}

The involutions $\HHL_1$ and $\HHL_2$ 
guarantee that the combinatorial matrix $L_{\mu}$ has the same structural 
features of the ordinary matrix (now called $\GF(L_{\mu})$) 
that can be seen in Figure~\ref{fig:Lmu}.  In more detail:

\begin{itemize}
\item Suppose $\la>_{\lex}\mu$ and $\la>_{\lex}\nu$.
 Then $\la\unlhd\nu$ is false, so $\HHL_2$ pairs and cancels all
 objects in $\mcF_2(\nu,\la)$, showing that $L_{\mu}(\la,\nu)=\emptyset$.
\item Suppose $\la=\nu>_{\lex}\mu$. In this case, the diagonal entry
 $L_{\mu}(\nu,\nu)$ is the fixed point set of $\HHL_2$ within
 $\mcF_2(\nu,\nu)$, which has an explicit exposed unit
 (see Example~\ref{ex:exp-unit2}).
\item Suppose $\la<_{\lex}\mu$ and $\la<_{\lex}\nu$.
 Then $\la'\unlhd\nu'$ is false, so $\HHL_1$ pairs and cancels
 all objects in $\mcF_1(\nu,\la')$, showing that $L_{\mu}(\la,\nu)=\emptyset$.
\item Suppose $\la=\nu<_{\lex}\mu$. In this case, the diagonal entry
 $L_{\mu}(\nu,\nu)$ is the fixed point set of $\HHL_1$ within
 $\mcF_1(\nu,\nu')$, which has an explicit exposed unit
 (see Example~\ref{ex:exp-unit1}).
\end{itemize}

Thus, $L_{\mu}$ always exhibits a lower-triangular structure in the
rows above row $\mu$ and an upper-triangular structure in the rows 
below row $\mu$. So, in a typical element of the combinatorial determinant
$\det(L_{\mu})$ as defined in~\S\ref{subsec:comb-mat}, the permutation
$w$ must be the identity map, and the list of matrix entries must
choose one filling from each diagonal entry $L_{\mu}(\nu,\nu)$.
By dropping $w$ and the entry from $L_{\mu}(\mu,\mu)$, we see that
\[ \det(L_{\mu})\bij \prod_{\nu\in\Par(n):\ \nu\neq\mu} L_{\mu}(\nu,\nu). \]
Once we have established $\det(L_{\mu})\zz\red\zv$, we can bijectively cancel
the factors $L_{\mu}(\nu,\nu)$, one at a time, using Theorem~\ref{thm:exp-unit}.

\section{Bijective Proof of the Main Reduction Step}
\label{sec:main-bij}

This section finishes the promised bijective proof of~\eqref{eq:mac-qt}
that was begun in~\S\ref{subsec:top-level}. We complete the main reduction step
by translating the linear-algebraic steps from~\S\ref{sec:strategy}
into explicit bijections and involutions. We need quite a few
auxiliary bijective results pertaining to monomial
plethysms and the precise connections between standard, positive,
and signed fillings. We refer to the ancillary paper~\cite{loehr-mpleth}
for proofs of the results we need for monomial plethysms, 
which are not mentioned in the AI preprint~\cite{P24}
due to its cheating at this stage, as described in the Introduction.
In~\cite{loehr-mpleth} we work with quasisymmetric and symmetric
functions using infinitely many variables $x_i$; all results used here
for $\Sym^n$ and $\QSym^n$ still hold for the specialization where we set 
$x_i=0$ for all $i>N\geq n$.

\subsection{Notational Convention}
\label{subsec:notation}

We frequently need to define and manipulate combinatorial matrices and 
vectors whose generating functions are transition matrices and
coordinate vectors discussed in~\S\ref{subsec:coord-matmap}.
It is cumbersome to invent entirely new notation for these combinatorial
matrices, but it is confusing to use the same notation for a combinatorial
matrix and its generating function. As a compromise, we introduce the
following notation. Suppose $V$ is a vector space with basis $\mcB$
and $\vv\in V$. We write $\cvec{\vv}{\mcB}$ for a combinatorial vector
that has generating function $[\vv]_{\mcB}$. If $W$ is another vector
space with basis $\mcC$ and $T:W\rightarrow V$ is a linear map, then
we write $\cmat{T}{\mcC}{\mcB}$ for a combinatorial matrix that has
generating function $\trmat{T}{\mcC}{\mcB}$. The notation can still be
misleading, since there are many combinatorial matrices with the same
generating function. We only use the notation when we have constructed
(with proof!) one specific combinatorial interpretation of the vector 
or matrix under consideration. 

For example, define $\cvec{C_{\nu}}{\FQ}$ to be the combinatorial
column vector whose entry in row $\be\in\Comp(n)$ is the set of
standard fillings $T:\dg(\nu)\rightarrow [N]$ with $\IDes(T)=\sub(\be)$,
weighted by $+q^{\inv_{\nu}(T)}t^{\maj_{\nu}(T)}$. 
The defining formula~\eqref{eq:HHL-FQ}
says precisely that $\GF(\cvec{C_{\nu}}{\FQ})=[C_{\nu}]_{\FQ}$.
Propositions~\ref{prop:HHL-M} and~\ref{prop:HHL-m} give analogous
combinatorial models $\cvec{C_{\nu}}{M}$ and $\cvec{C_{\nu}}{m}$
whose entries are sets of positive fillings. Also, Theorem~\ref{thm:Xsymm}
gives a bijective proof of Proposition~\ref{prop:HHL-m} 
from Proposition~\ref{prop:HHL-M}.

The bijective proof of~\eqref{eq:mac-qt} does not always need the
algebraic interpretations of combinatorial matrices and vectors
indicated by our choice of notation. But the sequence of bijective steps 
used to prove $A_{\mu}C\red L_{\mu}$ and $A_{\mu}\zz\red\zv$ would
be completely mysterious without knowing how
the underlying linear algebra is guiding these steps.

%

\subsection{Definition of Combinatorial Matrices $\cmat{P_z}{m}{m}$, 
$A_{\mu}$, etc.}
\label{subsec:def-Amu}

Recall that $P_z$ is the linear map sending $f\in\Sym^n$
to the plethysm $f[\xx(z-1)]$, where we often take $z=q$ or $z=t$.
The next result gives a combinatorial matrix we use to model 
$\trmat{P_z}{m}{m}$.

\begin{prop}\cite[Theorem~30 and Prop.~35]{loehr-mpleth}
For $\la,\nu\in\Par(n)$, the entry in row $\la$ and column $\nu$
of $\cmat{P_z}{m}{m}$ is the following set of signed, weighted objects
called \emph{$(z-1)$-brick tabloids of shape $\la$ and brick-type $\nu$}.
Each object is a filling of $\dg(\la)$ with horizontal bricks of 
lengths $\nu_1,\nu_2,\ldots$. Each cell of the diagram must be covered
by exactly one brick. The first (leftmost) brick in each row of
$\dg(\la)$ has either a $+$ or $-$ sign attached to it, while any remaining
bricks in each row have a $-$ sign. An object using $b$ negative bricks
and having $p$ cells covered by positive bricks has signed weight $z^p(-1)^b$.
If this $\la,\nu$-entry is not $\emptyset$, then $\la\unrhd\nu$
and $\la\geq_{\lex}\nu$. Thus, $\cmat{P_z}{m}{m}$ and $\trmat{P_z}{m}{m}$
are upper-triangular when partitions are listed in decreasing 
lexicographic order.
\end{prop}

\begin{example}
We display the objects for two entries in $\cmat{P_z}{m}{m}$ when $n=4$.
First, the entry in row $\la=(4)$ and column $\nu=(2,1,1)$ is this set
of objects:
\begin{center}
\epsfig{file=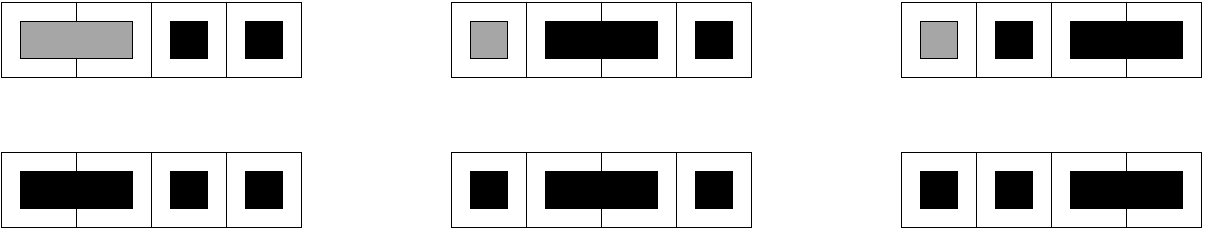,scale=0.5}
\end{center}
The grey bricks are positive, and the black bricks are negative.
The signed weights of these objects (in the order listed) are
$+z^2,+z,+z,-1,-1,-1$. Second, the entry in row $\la=(3,1)$ and
column $\nu=(2,1,1)$ is this set of objects:
\begin{center}
\epsfig{file=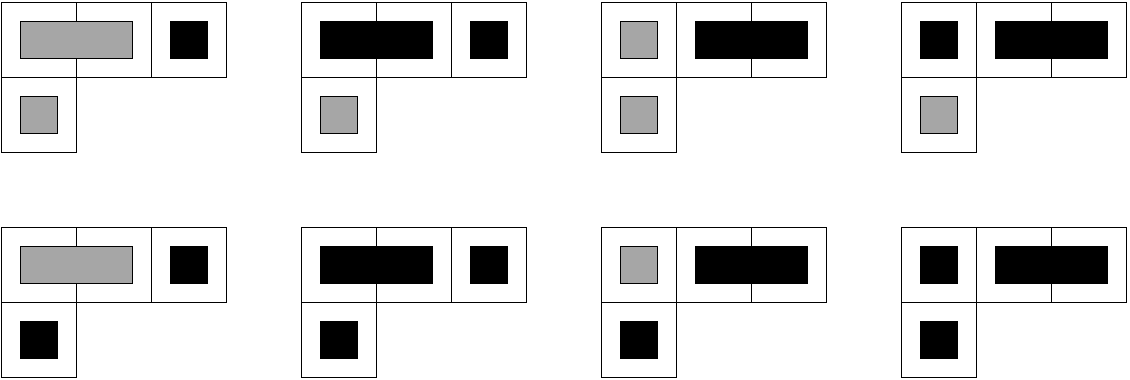,scale=0.5}
\end{center}
The signed weights are $-z^3$, $+z$, $-z^2$, $+z$,
 $+z^2$, $-1$, $+z$, $-1$. The transition matrix
$\GF(\cmat{P_z}{m}{m})=\trmat{P_z}{m}{m}$ is displayed here:
{\small
\[  \bbmatrix{
     ~ & (4) & (3,1) & (2,2) & (2,1,1) & (1,1,1,1)
\cr (4) & z^4-1 & -z^3-z+2 & -z^2+1 & z^2+2z-3 & -z+1
\cr (3,1) & 0 & z^4-z^3-z+1 & 0 & -z^3+3z-2 & (z-1)^2
\cr (2,2) & 0 & 0 & z^4-2z^2+1 & 2(z^2-1)(-z+1) & (1-z)^2
\cr (2,1,1) & 0 & 0 & 0 & (z^2-1)(z-1)^2 & -(z-1)^3
\cr (1,1,1,1) & 0 & 0 & 0 & 0 & (z-1)^4 } \]
}
\end{example}

We define the combinatorial matrix $A_{\mu}$, one row at a time,
using the specializations $\cmat{P_t}{m}{m}$ and $\cmat{P_q}{m}{m}$,
following the same cases as in~\S\ref{subsec:A_mu}:
\begin{itemize}
\item For each partition $\la>_{\lex}\mu$, row $\la$ of $A_{\mu}$ 
 is row $\la$ of $\cmat{P_t}{m}{m}$.
\item Row $\mu$ of $A_{\mu}$ is $[\{1\}\ \emptyset\ \emptyset\ \cdots\ 
 \emptyset]$, where the object $1$ in column $(n)$ has signed weight $+1$.
\item For each partition $\la<_{\lex}\mu$, row $\la$ of $A_{\mu}$
 is row $\la'$ of $\cmat{P_q}{m}{m}$.
\end{itemize}

\begin{example}\label{ex:det-A211}
Here is $\GF(A_{(2,1,1)})$:
{\small \[  \bbmatrix{
     ~ & (4) & (3,1) & (2,2) & (2,1,1) & (1,1,1,1)
\cr (4) & t^4-1 & -t^3-t+2 & -t^2+1 & t^2+2t-3 & -t+1
\cr (3,1) & 0 & t^4-t^3-t+1 & 0 & -t^3+3t-2 & (t-1)^2
\cr (2,2) & 0 & 0 & t^4-2t^2+1 & 2(t^2-1)(-t+1) & (1-t)^2
\cr (2,1,1) & 1 & 0 & 0 & 0 & 0
\cr (1,1,1,1) & q^4-1 & -q^3-q+2 & -q^2+1 & q^2+2q-3 & -q+1
} \] }
The determinant of this matrix is $t^9-qt^9$ plus terms involving
smaller powers of $t$. It may seem that we have the exposed
unit $t^9$ needed to cancel $\det(A_{(2,1,1)})$ bijectively.
But this is not true for our combinatorial interpretation!
This combinatorial determinant has a positive object of weight $t^{10}$
and a negative object of weight $t^{10}$, as is readily checked.
To invoke bijective division to cancel $\det(A_{\mu})$ for this choice
of $\mu$ (and many others), we would first need an explicit involution
reducing $\det(A_{\mu})$ to an improved cancelled version where
the exposed unit really is there.
\end{example}

We define $C=\cmat{\id}{\tilde{H}}{m}$ using Proposition~\ref{prop:HHL-m}.
The entry in row $\la$ and column $\nu$ is the set $\mcF(\nu,\la)$ of
positive fillings of shape $\nu$ and content $\la$, weighted by
$q^{\inv_{\nu}}t^{\maj_{\nu}}$. Column vector $\vv=\cvec{C_{\mu}}{m}$
is column $\mu$ of $C$. Column vector $\vv'=\cvec{C_{\mu'}(\xx;t,q)}{m}$
is column $\mu'$ of $C$ with $q$ and $t$ interchanged in the weights.
Column vector $\zz=\vv+(-\vv')$ has entries that are disjoint unions
of the entries for $\vv$ and $\vv'$, with all signs in $\vv'$ negative.

\subsection{Versions of Plethysm for Quasisymmetric Polynomials}
\label{subsec:pleth-qsym}

To continue, we need two extensions of the linear map $P_z$
from $\Sym^n$ to $\QSym^n$, which are special cases of the general
construction from~\cite[Sec.~4.5]{expose}. We use the signed alphabets
$\mcA_1$ and $\mcA_2$ from~\S\ref{subsec:signed-fillings}.
For $D\subseteq [n-1]$, let $W_{n,D}^{\mcA_1}$ be the set of
words $w=w_1w_2\cdots w_n$ that are weakly increasing relative to $<_1$
and satisfy: (a)~for all $k<n$ such that $w_k=w_{k+1}>0$, $k\not\in D$;
and (b)~for all $k<n$ such that $w_k=w_{k+1}<0$, $k\in D$.
Let $\num^+(w)$ and $\num^-(w)$ count occurrences of positive and negative 
letters in $w$, respectively.
Let $\sgn(w)=(-1)^{\num^-(w)}$, and let 
$\wt(w)=z^{\num^+(w)}\prod_{k=1}^n x_{|w_k|}$.  Define 
\[ P_z^{(1)}(\FQ_{n,D})=\GF(W_{n,D}^{\mcA_1})
       =\sum_{w\in W_{n,D}^{\mcA_1}} \sgn(w)\wt(w). \]
Extend by linearity to get a linear map on $\QSym^n$.
Define $W_{n,D}^{\mcA_2}$ and $P_z^{(2)}$ similarly, 
replacing $<_1$ by $<_2$ everywhere.
Section~5.1 of~\cite{loehr-mpleth} shows that $P_z^{(1)}$ 
and $P_z^{(2)}$ really do have outputs in $\QSym^n$.

As shown in~\cite[Sec.~4.5]{expose} and in~\cite[Theorem~14]{loehr-mpleth},
$P_z^{(1)}$ and $P_z^{(2)}$ both restrict to $P_z$ on the domain $\Sym^n$.
But these two maps on $\QSym^n$ are not the same, as seen
in Example~\ref{ex:Mpleth-mats} below. We need the following combinatorial
versions of the matrices $\trmat{P_z^{(1)}}{M}{M}$ and 
$\trmat{P_z^{(2)}}{M}{M}$.

\begin{prop}\cite[Theorem~24(b)]{loehr-mpleth}
For $\ga,\al\in\Comp(n)$, the entry in row $\ga$ and column $\al$
of $\cmat{P_z^{(1)}}{M}{M}$ is the following set of signed, weighted objects
called \emph{$\mcA_1$-words of brick-type $\al$ and (absolute) content $\ga$}.
Lay down horizontal bricks of lengths $\al_1,\al_2,\ldots$ (in this order)
in a single row. Fill each cell in a given brick with the same letter
chosen from $\mcA_1$ to form a word $w=w_1w_2\cdots w_n$ satisfying all
these conditions: (a) $w$ is weakly increasing relative to $<_1$; 
(b) consecutive bricks may be filled with the same negative letter 
but not the same positive letter; (c) for $i=1,2,\ldots,N$, the total
number of times $i$ and $\ov{i}$ occur in $w$ is $\ga_i$.
Such an object using $b$ negative bricks and $p$ positive letters 
has sign $(-1)^b$ and weight $z^p$. The same result holds for
$\cmat{P_z^{(2)}}{M}{M}$ using letters from $\mcA_2$ ordered by $<_2$.
\end{prop}

\begin{example}\label{ex:Mpleth-mats}
For $n=3$, we compute:
{\small 
\[  \trmat{P_z^{(1)}}{M}{M}= \bbmatrix{
          ~ & (3) & (2,1) & (1,2) & (1,1,1) 
\cr (3)     & z^3-1 & 1-z^2 & 1-z & z-1
\cr (2,1)   &  0    & z^3-z^2-z+1 & 0 & -z^2+2z-1
\cr (1,2)   &  0    &   0  & z^3-z^2-z+1 & -z^2+2z-1
\cr (1,1,1) &  0    &   0  &   0   & z^3-3z^2+3z-1 } \]
\[  \trmat{P_z^{(2)}}{M}{M}= \bbmatrix{
          ~ & (3) & (2,1) & (1,2) & (1,1,1) 
\cr (3)     & z^3-1 & 1-z^2 & 1-z & z-1
\cr (2,1)   &  0    & z^3-z^2 & 1-z & -z^2+2z-1
\cr (1,2)   &  0    &  -z^2+1 & z^3-z & -z^2+2z-1
\cr (1,1,1) &  0    &   0  &   0   & z^3-3z^2+3z-1 } \] }
We see that these two linear operators on $\QSym^3$ are not the same.
The entry in row $\ga=(2,1)$ and column $\al=(2,1)$ of
$\cmat{P_z^{(1)}}{M}{M}$ is the following set of words, 
where we delimit bricks with vertical bars:
\[\{|1\,1|2|,\ |1\,1|\ov{2}|,\ |\ov{1}\,\ov{1}|2|,\ |\ov{1}\,\ov{1}|\ov{2}|\} \]
The corresponding entry of $\cmat{P_z^{(2)}}{M}{M}$
is $\{|1\,1|2|,|1\,1|\ov{2}|\}$.
The entry in row $\ga=(2,1)$ and column $\al=(1,2)$
of $\cmat{P_z^{(1)}}{M}{M}$ is empty, while the same entry
in $\cmat{P_z^{(2)}}{M}{M}$ is $\{|2|\ov{1}\,\ov{1}|,|\ov{2}|\ov{1}\,\ov{1}|\}$.
\end{example}

The next lemma lets us \emph{bijectively} compare the action of $P_z$ 
on the $m$-expansion of $C_{\nu}$ to the action of $P_z^{(1)}$
or $P_z^{(2)}$ on the $M$-expansion of $C_{\nu}$. 
Theorem~\ref{thm:Xsymm} is crucial here.

\begin{lemma}\label{lem:m-vs-M}
For all $\la,\nu\in\Par(n)$,
\begin{equation}\label{eq:m-vs-M}
 \mbox{(entry in row $\la$ of $\cmat{P_z}{m}{m}\cdot\cvec{C_{\nu}}{m}$)}
\bij\mbox{(entry in row $\la$ of 
$\cmat{P_z^{(1)}}{M}{M}\cdot\cvec{C_{\nu}}{M}$).} 
\end{equation}
The analogous result holds using $\cmat{P_z^{(2)}}{M}{M}$.
\end{lemma}
\begin{proof}
A typical object on the left side of~\eqref{eq:m-vs-M} is a triple
$(\rho,U,T)$, where $\rho\in\Par(n)$, $U$ is a $(z-1)$-brick tabloid
of shape $\la$ and brick-type $\rho$, and $T$ is a positive filling of 
shape $\nu$ and content $\rho$.
A typical object on the right side of~\eqref{eq:m-vs-M} is a triple
$(\be,w,T^*)$, where $\be\in\Comp(n)$, $w$ is an $\mcA_1$-word
of brick-type $\be$ and content $\la$, and $T^*$ is a positive filling of 
shape $\nu$ and content $\be$.  

We map $(\rho,U,T)$ to $(\be,w,T^*)$ as follows.
Fill the positive brick (if any) in row $i$ of $\la$ with copies of $i$.
Fill all negative bricks in row $i$ of $\la$ with copies of $\ov{i}$.
Form $w$ by laying all these bricks in a single new row so letters
weakly increase relative to $<_1$. If there are multiple negative bricks
in some row $i$ of $\la$, these are transferred to $w$ in the same
order as they occur in this row. We see that $w$ is an $\mcA_1$-word
of content $\la$ having some brick-type $\be$ such that $\rho=\sort(\be)$. 
Using the bijections from Theorem~\ref{thm:Xsymm}, map $T\in\mcF(\nu,\rho)$
to $T^*\in\mcF(\nu,\be)$.

The inverse map from $(\be,w,T^*)$ to $(\rho,U,T)$ acts as follows.
Define $\rho=\sort(\be)$, and map $T^*$ to $T\in\mcF(\nu,\rho)$ by
the inverse of the bijection just mentioned. Form $U$ by filling
row $i$ of $\la$ with the unique brick in $w$ (if any) containing $i$,
followed by all bricks in $w$ containing $\ov{i}$ in the same order
as they occur in $w$. 

It is routine to check that we have defined SPWP bijections between 
the two sets. 
\end{proof}

\subsection{Standardization Bijections and Transition Matrices}
\label{subsec:stdz-bij-mat}

We described the standardization process for positive fillings
in~\S\ref{subsec:pos-fillings}. This process may be viewed as 
a bijection that maps positive fillings to standard fillings
augmented with extra data.  For $D\subseteq [n-1]$, let $W_{n,D}$ 
be the set of weakly increasing words $w=w_1w_2\cdots w_n$ with
letters in $[N]$ such that for all $k\in D$, $w_k<w_{k+1}$. 
These are exactly the words appearing in the definition of $\FQ_{n,D}$
(see~\S\ref{subsec:QSym}). Let the content of 
a word $w$ be the list $(c_1(w),\ldots,c_N(w))$ where $c_i(w)$ is the 
number of occurrences of $i$ in $w$.

We describe a bijection from the set $\mcF(\nu,\al)$
to the set of pairs $(w,S)$, where $S$ is a standard filling
of shape $\nu$ and $w\in W_{n,\IDes(S)}$ is a word with content $\al$.
Given $T\in\mcF(\nu,\al)$, define $\sigma(T)=(w,S)$ where
$S$ is the standardization of $T$ and $w$ is the word of content $\al$
consisting of all values $T(c)$ arranged in weakly increasing order.  
It is routine to check, using the definition of standardization,
that $w$ has strict ascents at positions $k\in\IDes(S)$.
We compute $\sigma^{-1}(w,S)$ by replacing the unique occurrence 
of $i$ in the standard filling $S$ by $w_i$, for $i=1,2,\ldots,n$.

Here is another formulation of the same result in the language
of bijective matrix algebra.

\begin{lemma}\label{lem:pos-stdz}
For all $\nu\in\Par(n)$, standardization bijections determine the
matrix equivalence
\[ \cvec{C_{\nu}}{M} \equiv \cmat{\id}{\FQ}{M}\cdot\cvec{C_{\nu}}{\FQ}. \]
\end{lemma}
\begin{proof}
We define the combinatorial column vectors $\cvec{C_{\nu}}{M}$
and $\cvec{C_{\nu}}{\FQ}$ using positive fillings and standard
fillings of shape $\nu$, respectively. As is well-known,
the algebraic transition matrix $\trmat{\id}{\FQ}{M}$ 
(with rows and columns indexed by compositions of $n$) has 
$\al,\be$-entry $1$ if $\sub(\be)\subseteq\sub(\al)$ and $0$ otherwise.
We define the combinatorial version $\cmat{\id}{\FQ}{M}$ as follows:
let the $\al,\be$-entry be the set containing the unique weakly
increasing word $w_{\al}$ of content $\al$ if $\sub(\be)\subseteq\sub(\al)$
and $\emptyset$ otherwise. The condition $\sub(\be)\subseteq\sub(\al)$
is exactly what is needed to guarantee $w_{\al}\in W_{n,\sub(\be)}$,
since $w_{\al}$ has strict ascents at exactly the positions in $\sub(\al)$.

The entry in row $\al$ of $\cvec{C_{\nu}}{M}$ is the 
weighted set $\mcF(\nu,\al)$. The entry in row $\al$ of
$\cmat{\id}{\FQ}{M}\cdot\cvec{C_{\nu}}{\FQ}$ is the set of triples
$(\be,w_{\al},S)$, where $\be\in\Comp(n)$ satisfies $\sub(\be)\subseteq
\sub(\al)$ and $S$ is a standard filling of shape $\nu$ with
$\IDes(S)=\sub(\be)$. Since the first component $\be$ of the triple can be
recovered from $S$, we can discard it and record only $(w_{\al},S)$. 
Then $\sigma$ gives the needed bijection between the two entries
in row $\al$.
\end{proof}

\begin{example}
For $n=3$, the matrices $\cmat{\id}{\FQ}{M}$ and $\trmat{\id}{\FQ}{M}$ are
shown here:
{\small \[ \bbmatrix{
          ~ & (3) & (2,1) & (1,2) & (1,1,1) 
\cr (3)     &  \{111\} & \emptyset & \emptyset & \emptyset 
\cr (2,1)   &  \{112\} & \{112\} & \emptyset & \emptyset
\cr (1,2)   &  \{122\} & \emptyset & \{122\} & \emptyset
\cr (1,1,1) &  \{123\} & \{123\} & \{123\} & \{123\} }_, \qquad 
\bbmatrix{~ & (3) & (2,1) & (1,2) & (1,1,1) 
\cr (3)     &  1 & 0 & 0 & 0
\cr (2,1)   &  1 & 1 & 0 & 0
\cr (1,2)   &  1 & 0 & 1 & 0
\cr (1,1,1) &  1 & 1 & 1 & 1 } \]}
\end{example}

We can treat standardization of signed 
fillings (\S\ref{subsec:signed-fillings}) in the same way.
This time, we obtain a bijection $\sigma_1$ mapping the
set $\mcF_1(\nu,\al)$ of type 1 signed fillings of shape $\nu$ and 
absolute content $\al$ onto the set of pairs $(w,S)$,
where $S$ is a standard filling of shape $\nu$ and 
$w\in W_{n,\IDes(S)}^{\mcA_1}$ has absolute content $\al$. 
We define $\sigma_1(T)=(w,S)$
where $S$ is the standardization of $T$ (using ordering $<_1$ on $\mcA_1$)
and $w$ is the list of signed values $T(c)$ written in weakly
increasing order according to $<_1$. The standardization rules for relabeling
equal positive letters or equal negative letters translate 
into conditions (a) and (b) in the definition of $W_{n,D}^{\mcA_1}$.
Let $T\in\mcF_1(\nu,\al)$ have sign and $q,t$-weight
as specified in~\eqref{eq:HHL-sign1}. Then the map $\sigma_1$ is SPWP 
if we let each negative letter in $w$ contribute $-1$ to the sign 
and each positive letter in $w$ contribute $q$ to the weight.
The inverse map sends $(w,S)$ to the signed filling $T$ obtained by
replacing the unique occurrence of $i$ in $S$ by $w_i$ for $i=1,2,\ldots,n$.
Similar comments apply to type 2 signed fillings, using $<_2$ everywhere
when defining $\sigma_2$, but now each positive letter in $w$
contributes $t$ to the weight.

\begin{lemma}\label{lem:signed-stdz}
For all $\nu\in\Par(n)$, standardization bijections determine the
matrix equivalences:
\[ \left[\mcF_1(\nu,\al)\right]_{\al\in\Comp(n)} 
    \equiv \cmat{P_q^{(1)}}{\FQ}{M}\cdot\cvec{C_{\nu}}{\FQ}; \]
\[ \left[\mcF_2(\nu,\al)\right]_{\al\in\Comp(n)} 
    \equiv \cmat{P_t^{(2)}}{\FQ}{M}\cdot\cvec{C_{\nu}}{\FQ}. \]
\end{lemma}
\begin{proof}
The proof is like that of Lemma~\ref{lem:pos-stdz},
once we define the two combinatorial matrices to match the
standardization process for signed fillings. For $\al,\be\in\Comp(n)$,
the $\al,\be$-entry of $\cmat{P_q^{(1)}}{\FQ}{M}$ is the set of 
$w\in W_{n,\sub(\be)}^{\mcA_1}$ where $w$ has absolute content $\al$
and sign and $q$-weight defined above. 
The $\al,\be$-entry of $\cmat{P_t^{(2)}}{\FQ}{M}$ is the set of 
$w\in W_{n,\sub(\be)}^{\mcA_2}$ where $w$ has absolute content $\al$
and sign and $t$-weight defined above. 
The standardization bijections $\sigma_1$ and $\sigma_2$ give
the matrix equivalences stated here.
\end{proof}

\subsection{Finishing the Main Reduction Step}
\label{subsec:remaining-mat-red}

Let $\la,\nu\in\Par(n)$. We need to show the $\la,\nu$-entry
of $A_{\mu}C$ reduces to $L_{\mu}(\la,\nu)$. 
Look at the case $\la>_{\lex}\mu$ first.
Starting with Lemma~\ref{lem:m-vs-M}, this result will follow from 
row $\la$ of the following chain of matrix equivalences and reduction steps:
\begin{align*}
\cmat{P_t^{(2)}}{M}{M}\cdot\cvec{C_{\nu}}{M} & \stackrel{(a)}\equiv
 \cmat{P_t^{(2)}}{M}{M}\cdot
 \left(\cmat{\id}{\FQ}{M}\cdot\cvec{C_{\nu}}{\FQ}\right)
\\ & \stackrel{(b)}\equiv
 \left(\cmat{P_t^{(2)}}{M}{M}\cdot
\cmat{\id}{\FQ}{M}\right)\cdot\cvec{C_{\nu}}{\FQ}
\\ & \stackrel{(c)}\red
  \cmat{P_t^{(2)}}{\FQ}{M}\cdot\cvec{C_{\nu}}{\FQ}
\\ & \stackrel{(d)}\equiv
   \left[\mcF_2(\nu,\al)\right]_{\al\in\Comp(n)}
\\ & \stackrel{(e)}\red
\left[\mbox{$\HHL_2$-fixed points in $\mcF_2(\nu,\al)$}\right]_{\al\in\Comp(n)}.
\end{align*}
Equivalences (a) and (d) use standardization bijections for positive 
fillings and type 2 signed fillings (respectively), as described in
Lemma~\ref{lem:pos-stdz} and Lemma~\ref{lem:signed-stdz}.
Step~(b) uses the associativity bijection for 
combinatorial matrix multiplication~\cite[Lemma 26(6)]{LM-bij}.
Step~(c) is proved in~\cite[Theorem~28]{loehr-mpleth} 
using an explicit SRWP involution.
Step~(e) applies the $\HHL_2$ involution to each entry $\mcF_2(\nu,\al)$.

The case $\la<_{\lex}\mu$ uses the same steps, replacing $P_t^{(2)}$ by
$P_q^{(1)}$, $\mcF_2$ by $\mcF_1$, $\HHL_2$ by $\HHL_1$, and taking
row $\la'$ of the matrix computation.
The case $\la=\mu$ is immediate from the definitions.

Let $\ee_{\mu}$ be the combinatorial column vector indexed by $\Par(n)$
with $\{1\}$ in position $\mu$ and $\emptyset$ in all other positions.
The reduction $A_{\mu}\vv\red\ee_{\mu}$ is the same as column $\mu$ of 
the reduction $A_{\mu}C\red L_{\mu}$, once we replace the unique object
in $L_{\mu}(\mu,\mu)$ by the symbol $1$.
The reduction $A_{\mu}\vv'\red\ee_{\mu}$ follows from analogous steps
applied to column $\mu'$ of $C$ with $q$ and $t$ switched.
Here we must use $P_t^{(1)}$ and $\HHL_1$ in rows $\la>_{\lex}\mu$,
while using $P_q^{(2)}$ and $\HHL_2$ in rows $\la<_{\lex}\mu$;
compare to the last paragraph of~\S\ref{subsec:A_mu}.

Finally, consider $\zz=\vv+(-\vv')$. In any row $\la\neq\mu$,
$A_{\mu}\zz$ reduces to $\emptyset$ since $A_{\mu}\vv$ and $A_{\mu}\vv'$
separately reduce to $\emptyset$ in this row. In row $\mu$,
$A_{\mu}\vv$ reduces to a single positive object while
$A_{\mu}\vv'$ reduces to a single negative object. Pairing these objects,
we get $(A_{\mu}\zz)_{\mu}\red\emptyset$, as needed.
(It is remarkable that this single pairing is the only initial connection
between the objects modeling $\tilde{H}_{\mu}(\xx;q,t)$
and those modeling $\tilde{H}_{\mu'}(\xx;t,q)$.)

\section{Comparison to the AI's Partial Proof}
\label{sec:compare-AI}

We conclude with a brief technical summary of the
AI preprint~\cite{P24}, with the goal of explaining more fully
the exact relationship between that paper and this one.
The body of the AI paper contains these 8 sections:
\begin{itemize}
\item 24A. An explicit owner-mixing adjacent-content reflection for HHL fillings
\item 24B. HHL signed endpoints and the full standardization carrier
\item 24C. A finite owned lift of universal symmetric-function identities
\item 24D. A unit-extreme elimination determinant and its ownership boundary
\item 24E. Dominance-upper variables with a finite owned denominator kernel
\item 24F. Square-free reconstruction needs only $(1-q)^n$
\item 24G. A finite-energy carrier for cancelling a signed common factor
\item 24H. Proposed all-size signed-plethystic conjugation construction
\end{itemize}
These section names give an idea of how unreadable the AI-generated paper is.
The paper is full of bizarre jargon that is rarely defined. Nevertheless,
some amazing mathematical ideas are hidden in this byzantine document.

Section~24A gives an obfuscated and more complicated version of the results 
in Section~\ref{sec:bij-symm-Xvars} of this paper, namely the bijective
proof of the symmetry of $C_{\mu}(\xx;q,t)$ in the $\xx$-variables.
Here and elsewhere, the AI makes relentless use of the Garsia--Milne
Involution Principle, without ever citing~\cite{GM-invo}, of course.
Nevertheless, after distilling the AI's proof into the streamlined version 
presented here, I consider this one of the best contributions of the AI paper.

Section~24B reviews material from~\cite{HHL-mac} including signed fillings,
standardization, the involutions $\HHL_1$ and $\HHL_2$ (called $\Psi$ and 
$\Phi$ there),
and the fixed points of these involutions. The AI was tasked with equating
the coefficients of $x_1x_2\cdots x_n$ on both sides of~\eqref{eq:mac-qt},
and it makes an interesting observation about this coefficient before
and after the plethystic substitution $P_q$ or $P_t$. Specifically,
it shows that
\[C_{\mu}[\xx(q-1);q,t]|_{x_1x_2\cdots x_n}
  =(q-1)^n C_{\mu}|_{x_1x_2\cdots x_n}, \]
\[C_{\mu}[\xx(t-1);q,t]|_{x_1x_2\cdots x_n}
  =(t-1)^n C_{\mu}|_{x_1x_2\cdots x_n}. \]
Because $(q-1)^n$ and $(t-1)^n$ have exposed units, we could
obtain the desired result for standard fillings by instead proving
{\small
\[ \sum_{T\in\mcF_1(\mu,(1^n))} 
(-1)^{\num^-(T)}q^{\num^+(T)+\inv_{\mu}(T)}t^{\maj_{\mu}(T)} \bij
   \sum_{U\in\mcF_2(\mu',(1^n))} 
(-1)^{\num^-(U)}q^{\num^+(U)+\maj_{\mu'}(U)}t^{\inv_{\mu'}(U)}. \]}
But the AI does not seem to pursue this approach in the later sections.

Section~24C contains the instance of cheating already quoted in the
Introduction. Most of this section is quite cryptic, but it seems the
AI is leaving out the bijective steps in Section~\ref{sec:main-bij}
of this paper by invoking an algebraic version of the same steps
to conclude that a needed bijection must exist. In general, every time
the AI paper invokes the ``owned lift of a universal symmetric-function
identity,'' we see another instance of this form of cheating.

Section~24D introduces the AI's linear relation matrix $M_{\mu}$,
which is analogous to but not identical to the matrix $A_{\mu}$ we used.
The version of $A_{\mu}$ in this paper takes certain rows from
$\cmat{P_z}{m}{m}$ with $z$ replaced by $q$ or $t$.
The AI's matrix $M_{\mu}$ instead takes certain rows from
$\cmat{P_z'}{s}{s}$ where $s$ refers to the \emph{Schur basis}
of $\Sym^n$ and $P_z'(f)=f[\xx(1-z)]$. Accordingly, the AI
needs a combinatorial column vector $\cvec{C_{\mu}}{s}$
whose components give the \emph{Schur expansion} of modified Macdonald
polynomials. The reader may object that no such combinatorial
interpretation is presently known. This does not bother the AI at all:
it simply multiplies the monomial expansion (modeled by positive fillings)
by a combinatorial Vandermonde determinant and extracts an appropriate
coefficient to get a messy \emph{signed} model for the Schur coefficients.
A similar approach is followed to get even messier combinatorial models for
the entries of $\cmat{P_z'}{s}{s}$ and $M_{\mu}$. One of many obscure
(or omitted) points is how these complicated objects eventually relate
to the type 1 and 2 signed fillings on which $\HHL_1$ and $\HHL_2$ act.

Section 24D-3 claims to show that $\det(M_{\mu})$ has an exposed unit
(thus allowing for a bijective division step later). But the reasoning
used involves algebraic steps, so that the exposed unit 
has not yet been identified at the required bijective level
(cf. Example~\ref{ex:det-A211} and the discussion of Section 24H-5 below).
In particular, the AI's equation~(12) calculates something analogous
to our $\det(A_{\mu})\det(C)=\det(L_{\mu})$. It uses this result and
other facts to identify the term of lowest $q$-degree and highest $t$-degree
in $\det(M_{\mu})$. Later, in Section 24D-6, the AI \emph{cheats} once
again to build an involution on its combinatorial model for 
$\det(M_{\mu})$ that reveals the required exposed unit. 
The key passage~\cite[pg. 18]{P24} where cheating occurs is quoted here:
\begin{quote}
For clarity, an entirely explicit auxiliary reduction is available: 
order the finite raw determinant marks by their full stored data; 
at each bidegree pair the ith positive and ith negative token, 
leaving their signed excess fixed. This reduction acts only on known 
determinant marks, independently of any native filling. It does not 
rank the unknown native grade fibres. Equations (13)-(15) prove that the
normalized survivors contain exactly one positive degree-zero unit and that 
every other survivor has positive integer energy.
\end{quote}

Section 24D also argues that $M_{\mu}c=\zv$ 
(the analogue of our $A_{\mu}\zz\red\zv$). Section 24D-5 gives
an incredibly terse proof sketch of our Proposition~\ref{prop:det-adj}(c),
without any citation of~\cite{LM-bij}, of course.

The exact purpose of Section 24E is obscure to me; it seems to be
multiplying the matrix equation by some ``kernel'' related to plethysm
in order to simplify the factors that must ultimately be cancelled
by bijective division. Section 24F refines this further (invoking
the ``owned lift'' of Section 24C again, so this is probably more
cheating) to simplify the extra factor to $(1-q)^n$ times the
reduced determinant of $M_{\mu}$. The more lucid Section 24G covers 
bijective division via geometric series in a form quite close to our
presentation at the end of Section~\ref{sec:bij-infra}.

Finally, Section 24H indicates how to assemble all the ingredients
(which previous sections of the paper list in a seemingly random order)
to obtain the requested bijection. Each invocation of the ``owned symmetric
lift'' from Section 24C is cheating. Ironically, the AI actually obtains
the full identity~\eqref{eq:mac-qt} after cheating once, then cheats
again to obtain the less general result involving standard fillings.
Section 24H-5 also references the earlier cheating in the analysis of
$D_{\mu}=\det(M_{\mu})$. The key line says: ``Cancel raw opposite-sign
auxiliary determinant tokens at each equal bidegree in their fixed order.''
This incoherent sentence is using (illegal!) rank-matching 
to get rid of signed objects at or above the critical $t$-degree and
thereby reveal the exposed unit object in $D_{\mu}$. The cheating passes
from the so-called \emph{raw} combinatorial model of $D_{\mu}$ to a 
more-cancelled \emph{reduced} model that is amenable to bijective division.

\subsection*{AI Disclaimer}
\label{subsec:AI}

The author of this paper studied the AI preprint~\cite{P24} that was
graciously provided to him by the authors of~\cite{CLIP-qtBench}.
The AI Claude Opus 5.5 wrote some programs to generate data
and found the explicit formulas in Remark~\ref{rem:diag-entry1}
and Remark~\ref{rem:diag-entry2}.
Claude Opus~5.6 proofread the paper, finding several minor mathematical errors 
and some typos, and suggested wording for a few of the corrections 
(notably the case analysis of $c$ and $c^-$ in~\S\ref{subsec:prove-lemX}). 
It also wrote a computer program implementing the full bijection, 
which confirmed that the map has the required properties for all 
partitions of size at most 4.
No further AI was used in the writing of this paper.


\end{document}